\documentclass[12pt]{amsart}

\usepackage[a4paper,margin=2.8cm]{geometry}
\usepackage{amsmath,amssymb,amsthm,mathtools}
\usepackage{enumitem}
\usepackage{microtype}
\usepackage[colorlinks=true,linkcolor=blue,citecolor=blue,urlcolor=blue]{hyperref}

\newtheorem{theorem}{Theorem}[section]
\newtheorem{proposition}[theorem]{Proposition}
\newtheorem{corollary}[theorem]{Corollary}
\newtheorem{lemma}[theorem]{Lemma}
\theoremstyle{definition}
\newtheorem{definition}[theorem]{Definition}
\theoremstyle{remark}
\newtheorem{remark}[theorem]{Remark}

\newcommand{\grad}{\operatorname{grad}}
\newcommand{\Ric}{\operatorname{Ric}}
\newcommand{\tr}{\operatorname{trace}}
\newcommand{\diver}{\operatorname{div}}
\newcommand{\nablabar}{\overline\nabla}
\newcommand{\Rbar}{\overline R}
\newcommand{\Bcal}{\mathcal B}

\DeclareMathOperator{\Div}{div}
\DeclareMathOperator{\trace}{trace}

\title[Biconservative Surfaces in LBCV]{
 Biconservative Surfaces in Lorentzian Bianchi--Cartan--Vranceanu Spaces}

\author{Hazal Yürük}
\address{Faculty of Arts and Sciences\\
Istanbul Technical University\\
Ayazağa Campus\\
34467 Maslak, Sarıyer\\
Istanbul, Türkiye}
\email{yuruk22@itu.edu.tr}

\begin{document}

\begin{abstract}
We study biconservative non-degenerate surfaces, both spacelike and
timelike, in the Lorentzian Bianchi--Cartan--Vranceanu spaces
$L^3_1(\kappa,\tau)$. We prove that every biconservative surface making
a constant angle with the Hopf vector field has constant mean curvature.
When the ambient space does not have constant sectional curvature, a
non-minimal biconservative surface has constant angle if and only if it
has constant mean curvature, and if and only if it is locally a Hopf
tube over a non-null curve of constant geodesic curvature in the base.
We then consider surfaces invariant under the one-parameter group of
isometries acting by rotations when the Hopf vector field is timelike
and by Lorentz boosts when it is spacelike. If the ambient space is
neither a Lorentzian product nor of constant sectional curvature, every
biconservative invariant surface has constant mean curvature. Each of
the two assumptions is necessary: if either is dropped, there are local invariant
biconservative surfaces with nonconstant mean curvature. Finally, we
characterize the proper biharmonic Hopf tubes, which outside constant
sectional curvature describe locally all proper biharmonic surfaces with
constant mean curvature or constant angle.
\end{abstract}

\subjclass[2020]{Primary: 58E20; Secondary: 53C42, 53C43.}
\keywords{Biconservative surfaces, biharmonic surfaces, Bianchi--Cartan--Vranceanu spaces, Lorentzian spaces}

\maketitle

\section{Introduction and statements of the results}\label{sec:intro}

A hypersurface $M^{n-1}$ in an $n$-dimensional Riemannian manifold $(N^n,h)$ is called \emph{biconservative} if
\begin{equation}\label{def-conservative-riemannian}
2 A(\grad f)+ f \grad f=2 f\operatorname{Ric}(\eta)^{\top}\,,
\end{equation}
where $A$ is the shape operator, $f=\trace A$ is the mean curvature function and $\Ric(\eta)^{\top}$ is the tangent  component of the Ricci curvature of $N$ in the direction of the unit normal $\eta$ of $M$ in $N$.

The notion of biconservative hypersurfaces, introduced in \cite{CaddeoEtAl2014}, can be considered as a natural generalization of minimal hypersurfaces and the idea behind its definition can be traced back to Hilbert \cite{Hilbert1924} when he defined the notion of \emph{stress-energy tensor} for a given variational problem. More precisely, the stress-energy
tensor associated with a variational problem is a symmetric $2$-covariant tensor $S$ which is conservative, i.e.\ $\Div S=0$, at critical points of the corresponding functional. 

Now, on the space of smooth maps $\varphi:(M,g)\to (N,h)$ between Riemannian manifolds, the \emph{bienergy} functional is defined as
\[
E_2(\varphi)=\frac{1}{2}\int_M|\tau(\varphi)|^2 \, v_g,
\]
where $\tau(\varphi)$ is the \emph{tension field} of the map, and the equation $\tau(\varphi)=0$ characterizes the \emph{harmonic maps}. Critical points of $E_2$ are called \emph{biharmonic maps} and they satisfy the corresponding Euler--Lagrange equation given by $\tau_2(\varphi)=0$, where $\tau_2(\varphi)$ is the \emph{bitension field} along the map $\varphi$. 

The stress-energy tensor $S_2$ for the bienergy was computed in \cite{Jiang1987} and it satisfies 
\[
\Div S_2=-\langle\tau_2(\varphi),d\varphi\rangle,
\]
thus conforming to the principle of a  stress-energy tensor for the
bienergy. If $\varphi:M\hookrightarrow (N^n,h)$ is a biharmonic isometric immersion, then $\tau_2(\varphi)=0$ and, consequently, $\Div S_2=0$. The converse is not true: an isometric immersion with $\Div S_2=0$ need not be biharmonic. From this observation the following definition was proposed in \cite{CaddeoEtAl2014}.
 \begin{definition}\label{def-biconservative}
 An immersed submanifold $\varphi:M\hookrightarrow(N,h)$ is called \emph{biconservative} if $\Div S_2=0$.
 \end{definition}
In the specific case of a hypersurface $\varphi:M^{n-1}\hookrightarrow(N^n,h)$, the condition of biconservativity becomes \eqref{def-conservative-riemannian}.

Nowadays,  the theory of biconservative  submanifolds has become a growing area of study, attracting numerous contributions to the field. For an overview, the reader may refer to the article by Fetcu \& Oniciuc \cite{FetcuOniciuc2022} or to the survey by B.-Y. Chen \cite{Chen2024}.

Of particular interest is the study of biconservative surfaces in a $3$-dimensional space. For instance, the local classification of biconservative surfaces in space forms was given in \cite{CaddeoEtAl2014} while the global behavior of such surfaces, particularly concerning their completeness, was studied in detail by Nistor in \cite{Nistor2016} and by Nistor \& Oniciuc in \cite{NistorOniciuc2022}. In \cite{Nistor2016}, Nistor posed the question of whether \emph{closed} (compact without boundary) biconservative surfaces exist in $\mathbb{S}^3$. A positive answer was given in \cite{MontaldoPampano2023}.

The notion of biconservative surfaces extends naturally to semi-Riemannian ambient spaces. For example, the explicit local classification of biconservative surfaces is known when the ambient space is a Lorentz $3$-space form (see \cite{Fu2015}). 

A natural next step
is to replace the ambient space form by a homogeneous three-manifold
with nonconstant sectional curvature. In the Riemannian setting this
was carried out in \cite{MontaldoOnnisPassamani2017} for the
Bianchi--Cartan--Vranceanu spaces. Two geometrically distinguished
classes were considered there: surfaces making a constant angle with
the Hopf vector field and surfaces invariant under the natural
one-parameter group of rotations.  Their surface equations are built on
the homogeneous-space formalism developed by Daniel
\cite{Daniel2007}.

The purpose of the present paper is to develop the corresponding theory
for Lorentzian Bianchi--Cartan--Vranceanu spaces.  We use the family
$L^3_1(\kappa,\tau)$ described systematically in
\cite{CalvarusoPellegrino2025}. More precisely, for $\kappa,\tau\in\mathbb R$
and a sign $\delta\in\{-1,1\}$, put
\[
\Lambda(x,y)=1+\frac\kappa4(x^2-\delta y^2),
\qquad
\mathcal A=\{(x,y,z)\in\mathbb R^3:\Lambda(x,y)>0\}.
\]
The Lorentzian BCV metric on $\mathcal A$ is
\begin{equation}\label{eq:LBCVmetric}
 g_{\kappa,\tau}
 =\frac{dx^2-\delta\,dy^2}{\Lambda^2}
 +\delta\left(
 dz+\frac{\tau(y\,dx-x\,dy)}{\Lambda}
 \right)^2.
\end{equation}
We denote the corresponding space by $L^3_1(\kappa,\tau)$.  The
projection $\pi(x,y,z)=(x,y)$ is a semi-Riemannian submersion onto a
surface of constant curvature $\kappa$: the base is Riemannian for
$\delta=-1$ and Lorentzian for $\delta=1$.
The fibers of $\pi$ are the integral curves of the unit Killing field
$E_3=\partial/\partial z$, the \emph{Hopf vector field}, which is
timelike for $\delta=-1$ and spacelike for $\delta=1$. The inverse image
under $\pi$ of a regular non-null curve of the base is called a
\emph{Hopf tube}.

Let $M^2$ be a non-degenerate oriented surface in $L^3_1(\kappa,\tau)$
with unit normal $\eta$ and shape operator $A$. We denote by
\[
\varepsilon=g(\eta,\eta)\in\{-1,1\},\qquad
\nu=g(E_3,\eta),\qquad
f=\operatorname{trace}A
\]
the causal character of $\eta$, the angle function and the mean
curvature function, and by $T$ the tangential component of the Hopf
vector field, so that
\[
E_3=T+\varepsilon\nu\eta.
\]
With these conventions the biconservative equation has the same formal
expression as in the Riemannian case,
\[
2A(\operatorname{grad}f)+f\operatorname{grad}f
=2f\,\operatorname{Ric}(\eta)^\top,
\]
the causal signs being hidden in the gradient and in the Ricci term (see
Section~\ref{sec:prelim}). For surfaces in $L^3_1(\kappa,\tau)$ the
Ricci term is
\[
\operatorname{Ric}(\eta)^\top
=-\delta(\kappa+4\tau^2)\nu T.
\]
Hence, if $\kappa+4\tau^2\neq0$, a non-minimal biconservative surface
with constant mean curvature (CMC) satisfies $\nu T=0$. We show that
this forces the Hopf vector field to be tangent to the surface at every
point, so that the surface is locally a Hopf tube and the geodesic
curvature of the base curve is determined by the mean curvature.

\begin{proposition}\label{prop:CMC-Hopf}
Let $M^2$ be a non-minimal CMC biconservative non-degenerate surface in
$L^3_1(\kappa,\tau)$ with $\kappa+4\tau^2\neq0$. At every point of $M$,
$T=E_3$ and $\nu=0$. Thus $M$ is locally a Hopf tube over a non-null curve
of constant geodesic curvature $k_g=-\varepsilon\delta\,f$, where $k_g$
is the signed geodesic curvature defined in \eqref{eq:kg-convention}.
\end{proposition}

Constant-angle surfaces in Lorentzian homogeneous geometries have been
studied, for example, in the Lorentzian Heisenberg group
\cite{OnnisPiu2017,Pellegrino2026} and in Berger-like anti-de Sitter
geometries \cite{CalvarusoEtAl2024}.  In the Riemannian BCV setting
the tangential component of the Hopf vector field has a fixed causal type.  In
the Lorentzian case, by contrast,
\[
g(T,T)=\delta-\varepsilon\nu^2,
\]
so even on a timelike surface the field $T$ may be spacelike or
timelike, and for $\delta=1$ it may be nonzero and null.  On a region
where $T$ is non-null we introduce
\[
\mu=\sqrt{|g(T,T)|},\qquad
\chi=\operatorname{sgn}g(T,T),
\]
and use the pseudo-orthonormal frame
\[
e_1=\frac{T}{\mu},\qquad e_2=Je_1,
\]
where $J$ is the operator $JX=\eta\wedge X$ of \eqref{eq:Jdef}.
The sign $\chi$ allows the spacelike and timelike cases to be treated
simultaneously.

For a constant-angle surface the derivative of $\nu$ vanishes and this
forces a special form of the shape operator.  Combining that form with
the biconservative equation and the Codazzi equation gives an algebraic equation in
$f^2$ with constant coefficients, so the mean curvature of a
biconservative constant-angle surface must be constant.  Together with Proposition~\ref{prop:CMC-Hopf} we
obtain the Lorentzian counterpart of Proposition~4.2 and
Theorem~4.4 of \cite{MontaldoOnnisPassamani2017}.  More precisely, we prove the following result.

\begin{theorem}\label{thm:helix-equivalence}
Every connected biconservative non-degenerate constant-angle surface in
$L^3_1(\kappa,\tau)$ has constant mean curvature. If $\kappa+4\tau^2\neq0$
and $M^2$ is a connected non-minimal biconservative non-degenerate
surface, the following statements are equivalent:
\begin{enumerate}[label=\textnormal{(\arabic*)}]
\item the angle function $\nu$ is constant;
\item $M$ has constant mean curvature;
\item $M$ is locally a Hopf tube over a non-null curve of constant geodesic
curvature in the base.
\end{enumerate}
\end{theorem}

The second part of the paper concerns invariant surfaces.  Outside the
constant sectional curvature case, $L^3_1(\kappa,\tau)$ has a
four-dimensional local Killing algebra.  Among a natural basis
$X_1,X_2,X_3,X_4$ of Killing fields (see Section~\ref{Killing vector fields}), the field $X_3$ has the
particularly simple coordinate expression
\[
X_3=\delta y\,\partial_x+x\,\partial_y.
\]
Its meaning depends on $\delta$.  If $\delta=-1$,
then
\[
X_3=-y\partial_x+x\partial_y
\]
generates ordinary circular rotations in the $(x,y)$-plane.  If
$\delta=1$, then
\[
X_3=y\partial_x+x\partial_y
\]
generates Lorentz boosts.

Consider first the case $\delta=-1$.  In cylindrical coordinates
$x=r\cos\theta$, $y=r\sin\theta$, one has
\[
g(X_3,X_3)
=\frac{r^2}{\Lambda^2}(1-\tau^2r^2).
\]
Thus the  rotational Killing vector field has spacelike orbits for
$r<1/|\tau|$, null orbits when $r=1/{|\tau|}$ 
and timelike orbits for $r>1/|\tau|$.  We refer to the null orbit set as
the \emph{light cylinder}.  This causal transition has no analogue in
the Riemannian BCV spaces, where the corresponding factor is
$1+\tau^2r^2$ and never vanishes.  All these statements are understood
within $\Lambda>0$; for $\tau\neq0$, the light cylinder belongs to this
domain precisely when $\kappa+4\tau^2>0$.

Despite this causal transition, the biconservative problem is rigid,
as the following result shows.

\begin{theorem}[Rotational rigidity]\label{thm:rotational}
Assume $\delta=-1$, $\tau\neq0$ and
$\kappa+4\tau^2\neq0$.  Let $M^2$ be a connected non-degenerate surface
invariant under the one-parameter group generated by $X_3$.  If $M$ is
biconservative, then its mean curvature function is constant.
Consequently, a non-minimal such surface is biconservative if and only if
it is locally an open part of a circular Hopf cylinder
\begin{equation}\label{eq:circular-cylinder}
r=r_0>0,\qquad \Lambda(r_0)>0,\qquad r_0\neq\frac{2}{\sqrt\kappa}\ \text{ if }\kappa>0,
\end{equation}
where, with a slight abuse of notation, $\Lambda(r)=1+\kappa r^2/4$.
\end{theorem}

The boost case $\delta=1$ exhibits additional causal phenomena.  If $\rho=x^2-y^2$, 
then
\[
g(X_3,X_3)
=\frac{\rho(\tau^2\rho-1)}{\Lambda^2}.
\]
Hence the possible null-orbit loci are the cone $\rho=0$, away from the
fixed axis $x=y=0$, and,
when $\tau\neq0$ and $\kappa+4\tau^2>0$, the hyperbola
$\rho=1/\tau^2$.  Moreover, the regions
$\rho>0$ and $\rho<0$ have different causal geometries.  A classification
based only on the orbit space would therefore have to be split into
several cases.

Instead, we construct an adapted ambient frame in each hyperbolic
region and compute the shape operator directly (the boost-invariant
surfaces are not assumed to have constant angle, so the constant-angle
shape operator of Section~\ref{sec:helix} is not available).  All causal sectors reduce to the same pair of scalar
equations.  On an open set where $\grad f\neq0$ these equations give two
incompatible values for the derivative of $f$; in fact they are the
same equations as in the rotational case.  The consequence is the
following rigidity theorem, extending the invariant rigidity phenomenon
of \cite[Theorem~5.3]{MontaldoOnnisPassamani2017} to Lorentz boosts and
their different causal sectors, without assuming constant mean curvature.

\begin{theorem}[Boost-invariant rigidity]\label{thm:boost-rigidity}
Assume
\[
\delta=1,\qquad \tau\neq0,\qquad \kappa+4\tau^2\neq0.
\]
Let $M^2$ be a connected non-degenerate surface invariant under the
one-parameter group generated by
\[
X_3=y\partial_x+x\partial_y.
\]
If $M$ is biconservative, then its mean curvature function is constant.
\end{theorem}

Combining the boost rigidity theorem with
Proposition~\ref{prop:CMC-Hopf} produces an explicit description of the
non-minimal examples.  They avoid the null cone and are Hopf tubes over
the two families of non-null boost orbits in the base.

\begin{corollary}\label{cor:boost-hopf}
Under the hypotheses of Theorem~\ref{thm:boost-rigidity}, every
non-minimal boost-invariant biconservative surface is locally a Hopf
tube over a non-null boost orbit in the base.  Up to the isometry
$(x,y,z)\mapsto(-x,-y,z)$, these are represented by
\begin{align}
\mathbf x_+(\theta,z)
&=(r_0\cosh\theta,r_0\sinh\theta,z),
\label{eq:boost-cylinder-plus}\\
\mathbf x_-(\theta,z)
&=(r_0\sinh\theta,r_0\cosh\theta,z),
\label{eq:boost-cylinder-minus}
\end{align}
with $r_0>0$, $\Lambda_\pm(r_0)>0$ and
$\psi_\pm(r_0)\neq0$, where
\[
\Lambda_\pm(r)=1\pm\frac{\kappa r^2}{4},
\qquad
\psi_\pm(r)=\frac1r\mp\frac{\kappa r}{4}.
\]
The first family is timelike, whereas the second family is spacelike.
Conversely, each tube with the stated radius conditions is non-minimal
and biconservative.
\end{corollary}

The two assumptions $\tau\neq0$ and $\kappa+4\tau^2\neq0$ in
Theorems~\ref{thm:rotational} and~\ref{thm:boost-rigidity}, that is, that
$L^3_1(\kappa,\tau)$ is neither a Lorentzian product nor a space of
constant sectional curvature, cannot be removed. Indeed, in
Proposition~\ref{prop:invariant-sharpness} we show that if $\tau=0$ and
$\kappa\neq0$, or if $\tau\neq0$ and $\kappa+4\tau^2=0$, then, for both
the rotational and the boost action, there exist local non-degenerate
invariant biconservative surfaces with nonconstant mean curvature.

Since every biharmonic surface is biconservative, the results above show
that, under the corresponding assumptions on $\kappa$ and $\tau$, the
proper biharmonic surfaces with constant mean curvature, with constant
angle, or invariant under $X_3$ are locally Hopf tubes.  It is therefore
natural to determine which Hopf tubes are proper biharmonic; for the
Riemannian BCV spaces, see \cite{OuWang2011}.

\begin{theorem}\label{thm:biharmonic-Hopf}
A connected non-degenerate Hopf tube in $L^3_1(\kappa,\tau)$ is proper
biharmonic if and only if its base curve has constant signed geodesic
curvature $k_g$ satisfying
\begin{equation}\label{eq:biharmonic-Hopf}
k_g^2=\varepsilon(\kappa+4\tau^2)>0.
\end{equation}
Thus the condition is $k_g^2=\kappa+4\tau^2>0$ for a timelike tube and
$k_g^2=-(\kappa+4\tau^2)>0$ for a spacelike tube. If $\kappa+4\tau^2\neq0$, every
proper biharmonic surface with constant mean curvature or constant
angle is locally one of these tubes.
\end{theorem}

Combining Theorem~\ref{thm:biharmonic-Hopf} with
Theorems~\ref{thm:rotational} and~\ref{thm:boost-rigidity} and
Corollary~\ref{cor:boost-hopf}, we obtain the radii of the proper
biharmonic invariant surfaces.

\begin{corollary}\label{cor:biharmonic-invariant-radii}
Under the hypotheses of Theorems~\ref{thm:rotational}
and \ref{thm:boost-rigidity}, the radii of the proper biharmonic
invariant surfaces are as follows.
\begin{enumerate}
\item The circular Hopf cylinders and the boost tubes $\mathbf{x}_+$
occur if and only if $\kappa>-2\tau^2$, which implies $\kappa+4\tau^2>0$. They occur at
the radius
\[
r_0=\frac{2}{\sqrt{2\kappa+4\tau^2}+\sqrt{\kappa+4\tau^2}}
\]
and, when $\kappa>0$, also at
\[
r_0=\frac{2}{\sqrt{2\kappa+4\tau^2}-\sqrt{\kappa+4\tau^2}}.
\]
\item The boost tubes $\mathbf{x}_-$ occur if and only if
$\kappa+4\tau^2<0$. They occur at the two radii
\[
r_0=\frac{2}{\sqrt{-2\kappa-4\tau^2}\pm\sqrt{-\kappa-4\tau^2}}.
\]
\end{enumerate}
\end{corollary}

The paper is organized as follows.  Section~\ref{sec:prelim} recalls
the geometry of Lorentzian BCV spaces, the Ricci operator and the
relevant Killing fields, and gives a brief account of the tension and
bitension fields leading to the biconservative hypersurface equation.
Section~\ref{sec:helix} contains the proofs of
Proposition~\ref{prop:CMC-Hopf} and
Theorem~\ref{thm:helix-equivalence}.  Section~\ref{sec:invariant}
contains the proofs of Theorem~\ref{thm:rotational},
Theorem~\ref{thm:boost-rigidity} and
Corollary~\ref{cor:boost-hopf}, as well as the causal character of the
circular Hopf cylinders and the sharpness examples. Section~\ref{sec:biharmonic} contains the proofs of
Theorem~\ref{thm:biharmonic-Hopf} and Corollary~\ref{cor:biharmonic-invariant-radii}. Appendix~\ref{app:sectors} supplies the sector computations.

\section{Preliminaries}\label{sec:prelim}

We work with the space $L^3_1(\kappa,\tau)=(\mathcal A,g_{\kappa,\tau})$
defined in \eqref{eq:LBCVmetric}, following the notation of
\cite{CalvarusoPellegrino2025}.  The pseudo-orthonormal frame
\begin{equation}\label{eq:ambient-frame}
E_1=\Lambda\partial_x-\tau y\partial_z,\qquad
E_2=\Lambda\partial_y+\tau x\partial_z,\qquad
E_3=\partial_z
\end{equation}
(see Section~2 of \cite{CalvarusoPellegrino2025} and, for the
timelike-fiber case, \cite{Yildirim2012}) satisfies
\begin{equation}\label{eq:ambient-signs}
g(E_1,E_1)=1,\qquad g(E_2,E_2)=-\delta,\qquad
g(E_3,E_3)=\delta.
\end{equation}
The field $E_3$ is a unit Killing field tangent to the fibers of $\pi$;
we call it the Hopf vector field.  The inverse image of a regular
non-null curve in the base will be called a Hopf tube.

The basic identifications and the submersion description are discussed in
Section~2 of \cite{CalvarusoPellegrino2025}.  In particular, the cases
$L^3_1(0,0)$, $L^3_1(0,\tau)$ and $L^3_1(\kappa,0)$ give, respectively,
Minkowski space, Lorentzian Heisenberg geometries and Lorentzian product
geometries.  The condition
\[
\kappa+4\tau^2=0
\]
corresponds to constant sectional curvature $-\tau^2$.  This is negative
when $\tau\neq0$ and zero when $\kappa=\tau=0$.

We use the curvature convention
\[
\Rbar(X,Y)Z=\nablabar_X\nablabar_YZ-\nablabar_Y\nablabar_XZ
-\nablabar_{[X,Y]}Z,
\qquad
\Ric(X,Y)=\operatorname{trace}\{Z\mapsto\Rbar(Z,X)Y\}.
\]
To fix the cross-product sign explicitly, let $\omega$ be the volume
form with $\omega(E_1,E_2,E_3)=1$ and define
$g(X\wedge Y,Z)=-\omega(X,Y,Z)$.  Thus
\[
E_1\wedge E_2=-\delta E_3,\qquad
E_2\wedge E_3=-E_1,\qquad
E_3\wedge E_1=\delta E_2.
\]
The covariant derivative of the Hopf vector field is part of the
standard connection formulas of these spaces (compare Section~2 of
\cite{CalvarusoPellegrino2025} and, for $\kappa=0$, equation~(2.6) of
\cite{Pellegrino2026}); with our orientation it reads
\begin{equation}\label{eq:nablaE3}
\nablabar_XE_3=-\delta\tau\,(X\wedge E_3).
\end{equation}

\subsection{The Ricci operator}

Let $Q$ be the Ricci operator, $\Ric(X,Y)=g(QX,Y)$.  We obtain it by
contracting the LBCV curvature tensor of
\cite[Proposition~2.6]{CalvarusoPellegrino2025}.  With respect to the
frame \eqref{eq:ambient-frame},
\[
QE_1=(\kappa+2\tau^2)E_1,\qquad
QE_2=(\kappa+2\tau^2)E_2,\qquad
QE_3=-2\tau^2E_3.
\]
Equivalently,
\begin{equation}\label{eq:RicciOperator}
QX=(\kappa+2\tau^2)X
-\delta(\kappa+4\tau^2)g(X,E_3)E_3.
\end{equation}
In particular, if $\kappa+4\tau^2=0$ then $Q=-2\tau^2I$; since
$L^3_1(\kappa,\tau)$ is three-dimensional, this means that it has
constant sectional curvature $-\tau^2$, as recalled above.

Now, let $M^2\hookrightarrow L^3_1(\kappa,\tau)$ be an oriented non-degenerate surface,
let $\eta$ be a unit normal and put
\begin{equation}\label{eq:epsilon}
\varepsilon=g(\eta,\eta)\in\{-1,1\}.
\end{equation}
Thus $M$ is spacelike when $\varepsilon=-1$ and timelike when
$\varepsilon=1$.  We define
\begin{equation}\label{eq:nuT}
\nu=g(E_3,\eta),\qquad
E_3=T+\varepsilon\nu\eta.
\end{equation}
Taking norms gives
\begin{equation}\label{eq:Tnorm}
g(T,T)=\delta-\varepsilon\nu^2.
\end{equation}
From \eqref{eq:RicciOperator} we immediately obtain
\begin{proposition}\label{prop:RicciTangential}
For every non-degenerate surface $M^2\hookrightarrow L^3_1(\kappa,\tau)$,
\begin{equation}\label{eq:RicciTangential}
 {\Ric(\eta)^\top=Q(\eta)^\top
=-\delta(\kappa+4\tau^2)\nu T.}
\end{equation}
\end{proposition}
Indeed, by \eqref{eq:RicciOperator},
$Q\eta=(\kappa+2\tau^2)\eta-\delta(\kappa+4\tau^2)\nu E_3$, and the
tangential part of $E_3$ is $T$.

\subsection{The biconservative equation}

We briefly recall the variational quantities which motivate the
biconservative condition.  For the bienergy stress-energy tensor and its
conservation law we refer to Jiang \cite{Jiang1987}.
Let
\[
\varphi:(M^m,g)\longrightarrow (N^n,h)
\]
be a smooth map between semi-Riemannian manifolds and let
$\{e_i\}_{i=1}^m$ be a local pseudo-orthonormal frame, with
$g(e_i,e_i)=\epsilon_i\in\{-1,1\}$ (not to be confused with the
causal character $\varepsilon$ of the unit normal).  The tension field is the
pseudo-trace of the second fundamental form of the map,
\begin{equation}\label{eq:tension-general}
\tau(\varphi)
=\sum_{i=1}^m\epsilon_i
\left\{
\nabla^\varphi_{e_i}d\varphi(e_i)
-d\varphi(\nabla_{e_i}e_i)
\right\},
\end{equation}
and its vanishing is the Euler--Lagrange equation of the energy
\[
E(\varphi)=\frac{1}{2}\int_M |d\varphi|^2\, v_g;
\]
the maps with $\tau(\varphi)=0$ are the harmonic maps. The tension field
$\tau(\varphi)$ and the bitension field $\tau_2(\varphi)$ below are
always written with their argument, to distinguish them from the
parameter $\tau$ of $L^3_1(\kappa,\tau)$. The bienergy
\[
E_2(\varphi)=\frac{1}{2}\int_M |\tau(\varphi)|^2\, v_g
\]
is a higher order energy and, with the curvature convention used in
this paper, its Euler--Lagrange equation is $\tau_2(\varphi)=0$, where
\begin{equation}\label{eq:bitension-general}
\tau_2(\varphi)
=
\sum_{i=1}^m\epsilon_i
\left\{
\nabla^\varphi_{e_i}\nabla^\varphi_{e_i}\tau(\varphi)
-\nabla^\varphi_{\nabla_{e_i}e_i}\tau(\varphi)
-R^N\bigl(d\varphi(e_i),\tau(\varphi)\bigr)d\varphi(e_i)
\right\}.
\end{equation}
For semi-Riemannian isometric immersions, the tangential and normal
components of $\tau_2(\varphi)$ are given in Proposition~2.3 of
\cite{SenEtAl2021}. The stress-energy tensor $S_2$ of the bienergy
satisfies $\operatorname{div}S_2=-\langle\tau_2(\varphi),d\varphi\rangle$,
and an isometric immersion is called \emph{biconservative} when
$\operatorname{div}S_2=0$, that is, when the tangential component of
$\tau_2(\varphi)$ vanishes.

We now specialize to a non-degenerate surface
$M^2\hookrightarrow L^3_1(\kappa,\tau)$.  The shape operator is defined by
\[
\nablabar_X\eta=-AX,
\]
and we use throughout
\begin{equation}\label{eq:fdefinition}
f=\tr A.
\end{equation}
The second fundamental form, the mean curvature vector and, by
\eqref{eq:tension-general}, the tension field of the immersion are
\[
B(X,Y)=\varepsilon g(AX,Y)\eta,\qquad
\vec H=\frac{\varepsilon f}{2}\eta,\qquad
\tau(\varphi)=2\vec H=\varepsilon f\eta.
\]

\begin{proposition}\label{prop:general-biconservative}
Let $M^2$ be a non-degenerate surface of a semi-Riemannian
three-manifold and let $f=\tr A$.  Then $M$ is
biconservative if and only if
\begin{equation}\label{eq:general-biconservative}
 {2A(\grad f)+f\grad f
=2f\Ric(\eta)^\top.}
\end{equation}
\end{proposition}

\begin{proof}
This is the hypersurface specialization of the tangential equation in
Propositions~2.3--2.4 of \cite{SenEtAl2021}; in the Riemannian case it is
Theorem~2.2 of \cite{CaddeoEtAl2014}.  We include the short derivation in
our conventions because it fixes the Lorentzian signs.
Let $\{e_1,e_2\}$ be a local pseudo-orthonormal tangent frame,
$g(e_i,e_j)=\epsilon_i\delta_{ij}$, and choose it geodesic at a fixed
point.  Since $\tau(\varphi)=\varepsilon f\eta$ and
$\nablabar_{e_i}(f\eta)=e_i(f)\eta-fAe_i$, one has
\[
\nablabar_{e_i}\nablabar_{e_i}(f\eta)
=e_i(e_i(f))\,\eta-2e_i(f)Ae_i-f\,\nablabar_{e_i}(Ae_i),
\]
so that
\[
\bigl(\nablabar_{e_i}\nablabar_{e_i}(f\eta)\bigr)^\top
=-2e_i(f)Ae_i-f\nabla_{e_i}(Ae_i).
\]
After taking the pseudo-trace, we obtain
\[
\sum_i\epsilon_i
\bigl(\nablabar_{e_i}\nablabar_{e_i}(f\eta)\bigr)^\top
=-2A(\grad f)-f\,\diver A.
\]
The contracted Codazzi equation gives
\begin{equation}\label{eq:divA}
\diver A=\grad f-\Ric(\eta)^\top.
\end{equation}
Indeed, for $Z$ tangent, the Codazzi equation
$(\nabla_XA)Y-(\nabla_YA)X=-(\Rbar(X,Y)\eta)^\top$ and the symmetry of
$\nabla_{e_i}A$ give
\[
g(\diver A,Z)=\sum_i\epsilon_i\,g\bigl(e_i,(\nabla_{e_i}A)Z\bigr)
=Z(f)-\sum_i\epsilon_i\,g\bigl(\Rbar(e_i,Z)\eta,e_i\bigr)
=Z(f)-\Ric(Z,\eta).
\]
Moreover,
\[
\left(\sum_i\epsilon_i\Rbar(e_i,\eta)e_i\right)^\top
=-\Ric(\eta)^\top.
\]
Consequently, by \eqref{eq:bitension-general} with
$\tau(\varphi)=\varepsilon f\eta$,
\begin{align*}
\tau_2(\varphi)^\top
&=\varepsilon\bigl(-2A(\grad f)-f\diver A+f\Ric(\eta)^\top\bigr)\\
&=-\varepsilon\bigl(2A(\grad f)+f\grad f-2f\Ric(\eta)^\top\bigr).
\end{align*}
Its vanishing is therefore equivalent to
\eqref{eq:general-biconservative}.
\end{proof}

Combining Proposition~\ref{prop:RicciTangential} with
Proposition~\ref{prop:general-biconservative} gives that a  non-degenerate surface
$M^2\hookrightarrow L^3_1(\kappa,\tau)$ is biconservative if and only if
\begin{equation}\label{eq:LBCV-biconservative}
2A(\grad f)+f\grad f
+2\delta(\kappa+4\tau^2)f\nu T=0.
\end{equation}

\subsection{Killing vector fields}\label{Killing vector fields}

When $L^3_1(\kappa,\tau)$ does not have constant sectional curvature,
its local Killing algebra is four-dimensional, and a basis is given in
Section~2 of \cite{CalvarusoPellegrino2025}:
\begin{align}
X_1={}&\left(1+\delta\frac{\kappa y^2}{2\Lambda}\right)E_1
+\frac{\kappa xy}{2\Lambda}E_2
+\frac{2\tau y}{\Lambda}E_3,\notag\\
X_2={}&-\delta\frac{\kappa xy}{2\Lambda}E_1
+\left(1-\frac{\kappa x^2}{2\Lambda}\right)E_2
-\frac{2\tau x}{\Lambda}E_3,\notag\\
X_3={}&\frac{\delta y}{\Lambda}E_1
+\frac{x}{\Lambda}E_2
-\frac{\tau(x^2-\delta y^2)}{\Lambda}E_3,
\label{eq:Killing-basis}\\
X_4={}&E_3.\notag
\end{align}
In coordinate form,
\begin{equation}\label{eq:X3-coordinate}
 {X_3=\delta y\partial_x+x\partial_y.}
\end{equation}
The flow of $X_3$ preserves $x^2-\delta y^2$ and $z$, and is therefore
complete on $\mathcal A$.  
Moreover, $X_3$ is the circular rotation generator when $\delta=-1$ and the
Lorentzian boost generator when $\delta=1$.  We study both actions below.
Their orbit geometries are substantially different: in the circular
case the causal transition occurs across a light cylinder, whereas the
boost action also possesses a null cone and two inequivalent hyperbolic
regions.

\section{Proofs for constant-angle and CMC surfaces}\label{sec:helix}

A surface $M^2\hookrightarrow L^3_1(\kappa,\tau)$ is called a constant-angle (or helix) surface if the function
$\nu=g(E_3,\eta)$ is constant.  
For $X$ tangent to $M$, define the operator $J$ by
\begin{equation}\label{eq:Jdef}
JX=\eta\wedge X.
\end{equation}
Then
\[
J^2=\varepsilon I,
\qquad
g(JX,JY)=-\varepsilon g(X,Y),
\qquad
g(JX,Y)=-g(X,JY).
\]
Differentiating \eqref{eq:nuT} and using \eqref{eq:nablaE3} yields the
following identities:
\begin{align}
\nabla_XT&=\varepsilon\nu\bigl(AX+\delta\tau JX\bigr),
\label{eq:nablaT}\\
X(\nu)&=-g(AX,T)-\delta\tau g(JX,T).
\label{eq:nuDerivative}
\end{align}
Indeed, for $X$ tangent, \eqref{eq:nuT} gives
\[
\nablabar_XE_3=\nabla_XT
+\varepsilon\bigl(g(AX,T)+X(\nu)\bigr)\eta-\varepsilon\nu AX,
\]
while \eqref{eq:nablaE3}, together with $X\wedge\eta=-JX$ and
$X\wedge T=\varepsilon g(JX,T)\eta$, gives
\[
\nablabar_XE_3=-\delta\tau\,X\wedge(T+\varepsilon\nu\eta)
=\varepsilon\delta\tau\nu\,JX-\varepsilon\delta\tau\,g(JX,T)\eta .
\]
Comparing tangential and normal components gives \eqref{eq:nablaT} and
\eqref{eq:nuDerivative}.
They are the Lorentzian counterparts
of equation~(3.7) in \cite{MontaldoOnnisPassamani2017}; for the
Lorentzian Heisenberg specialization $\kappa=0$, compare equation~(3.16)
of \cite{Pellegrino2026}.  

In particular, on a constant-angle surface,
\begin{equation}\label{eq:constant-angle-relation}
g(AX,T)=-\delta\tau g(JX,T).
\end{equation}
The next lemma will be used in the proofs of the main results.

\begin{lemma}\label{lem:exceptional-T}
Let $M^2\hookrightarrow L^3_1(\kappa,\tau)$ be a non-degenerate surface.
\begin{enumerate}
\item[(a)] On an open set where $T=0$, one has $\tau=0$ and $A=0$.
\item[(b)] On an open set where $T$ is nonzero and null, one has
$f=2\lambda\tau$, where $\lambda\in\{-1,1\}$ is locally constant.
If $M$ is biconservative, such an open set requires $\tau(\kappa+4\tau^2)=0$.
\item[(c)] If $M$ is biconservative, $\kappa+4\tau^2\neq0$, and $f$ is a
nonzero constant, then $T=E_3$ and $\nu=0$ everywhere.
\end{enumerate}
\end{lemma}

\begin{proof}
If $T=0$ on an open set, then $\nu^2=1$ there by \eqref{eq:Tnorm}, and
\eqref{eq:nablaT} gives $A=-\delta\tau J$. Since $A$ is self-adjoint
and $J$ is skew-adjoint, both sides vanish. As $J^2=\varepsilon I$,
we obtain $\tau=0$ and $A=0$.

Suppose next that $T$ is nonzero and null on an open set. A nonzero
null vector can be tangent only to a timelike surface, so
$\varepsilon=1$, and then \eqref{eq:Tnorm} gives $\delta=1$ and
$\nu^2=1$. In particular $\nu$ is locally constant.
By \eqref{eq:constant-angle-relation} and the skew-adjointness of $J$,
\[
AT=\tau JT.
\]
Since $J$ is skew-adjoint, $g(JT,T)=0$; on a Lorentzian plane the
vectors orthogonal to a nonzero null vector are its multiples, so
$JT=\lambda T$, and $J^2=I$ gives $\lambda\in\{-1,1\}$, which is locally
constant by continuity.
Choose a null tangent field $L$ such that $g(T,L)=1$. Since
$AT=\lambda\tau T$, self-adjointness gives $g(AL,T)=g(L,AT)=\lambda\tau$,
hence $AL=aT+\lambda\tau L$ for
some function $a$, and the trace of $A$ in the basis $(T,L)$ is
$f=2\lambda\tau$. For a biconservative
surface, since $f$ is locally constant, \eqref{eq:LBCV-biconservative} gives $(\kappa+4\tau^2)f\nu T=0$,
so $\tau(\kappa+4\tau^2)=0$ on this open set.

For (c), since $\grad f=0$ and $(\kappa+4\tau^2)f\neq0$,
equation~\eqref{eq:LBCV-biconservative} gives $\nu T=0$.
At a zero of $T$, the function $\nu$ would be nonzero on a
neighborhood and would force $T=0$ throughout that neighborhood.
Part (a) would then give $f=0$ there, contradicting the hypothesis.
Therefore $T\neq0$ and $\nu=0$ everywhere.
\end{proof}

Assume that $T$ is non-null. Set
\begin{equation}\label{eq:muchi}
\mu=\sqrt{|g(T,T)|}=\sqrt{|\delta-\varepsilon\nu^2|},
\qquad
\chi=\operatorname{sgn}g(T,T)\in\{-1,1\},
\end{equation}
and define
\begin{equation}\label{eq:adapted-frame}
e_1=\frac{T}{\mu},\qquad e_2=Je_1.
\end{equation}
Then
\begin{equation}\label{eq:adapted-signs}
g(e_1,e_1)=\chi,\qquad
g(e_2,e_2)=-\varepsilon\chi,\qquad
g(e_1,e_2)=0.
\end{equation}
When $\delta=1$ on a timelike surface, $\chi=1$ if $\nu^2<1$
and $\chi=-1$ if $\nu^2>1$. In the other cases $\chi$ is determined
by the causal characters: $\chi=1$ on spacelike surfaces, and $\chi=-1$
on timelike surfaces when $\delta=-1$.

\begin{remark}\label{rem:nullT}
By the proof of Lemma~\ref{lem:exceptional-T}(b), $T$ can be
nonzero and null only if $\delta=\varepsilon=1$ and $\nu^2=1$. At such points the frame
\eqref{eq:adapted-frame} is undefined. Lemma~\ref{lem:exceptional-T}
excludes open regions of this type for biconservative surfaces when
$\tau(\kappa+4\tau^2)\neq0$.
\end{remark}

\begin{proposition}\label{prop:helix-shape}
Let $M^2\hookrightarrow L^3_1(\kappa,\tau)$ be a constant-angle non-degenerate surface and suppose $T$ is
non-null.  With respect to the adapted frame
\eqref{eq:adapted-frame},
\begin{equation}\label{eq:shape-unified}
Ae_1=\delta\tau e_2,
\qquad
Ae_2=-\varepsilon\delta\tau e_1+f e_2.
\end{equation}
\end{proposition}

\begin{proof}
This calculation is the Lorentzian analogue of the matrix computation in
equation~(3.9) and in the proof of Proposition~4.2 of
\cite{MontaldoOnnisPassamani2017}.  In the
Heisenberg case it may also be compared with Proposition~4.1 of
\cite{Pellegrino2026}, after translating conventions.
Since $T=\mu e_1$ and $g(Je_1,e_1)=0$, equation
\eqref{eq:constant-angle-relation} with $X=e_1$ gives $g(Ae_1,e_1)=0$,
hence $Ae_1=b\,e_2$ for some function $b$. With $X=e_2$, using
$Je_2=J^2e_1=\varepsilon e_1$, it gives
\[
\mu\, g(Ae_1,e_2)=g(Ae_2,T)=-\delta\tau\, g(Je_2,T)
=-\varepsilon\delta\tau\chi\mu .
\]
Since $g(Ae_1,e_2)=b\,g(e_2,e_2)=-\varepsilon\chi b$, we get
$b=\delta\tau$. By self-adjointness,
$g(Ae_2,e_1)=g(e_2,Ae_1)=-\varepsilon\chi\delta\tau$, so the
$e_1$-component of $Ae_2$ is $-\varepsilon\delta\tau$; its
$e_2$-component is $f$, because $\tr A=f$ and $g(Ae_1,e_1)=0$. This
yields \eqref{eq:shape-unified}.
\end{proof}

For later use, write
\begin{equation}\label{eq:f1f2}
f_1=e_1(f),\qquad f_2=e_2(f).
\end{equation}
Since $\grad f=\sum_i g(e_i,e_i)\,e_i(f)\,e_i$, \eqref{eq:adapted-signs}
gives
\begin{equation}\label{eq:gradf-unified}
\grad f=\chi\bigl(f_1e_1-\varepsilon f_2e_2\bigr),
\end{equation}
and Proposition~\ref{prop:helix-shape} gives
\begin{equation}\label{eq:Agradf-unified}
A(\grad f)=\chi\left[
\delta\tau f_2e_1+
(\delta\tau f_1-\varepsilon f f_2)e_2
\right].
\end{equation}

\begin{proposition}\label{prop:helix-BC-system}
Let $M^2\hookrightarrow L^3_1(\kappa,\tau)$ be a constant-angle surface with non-null $T$.  Then the
biconservative equation is equivalent to
\begin{equation}\label{eq:helix-BC-system}
 {
\begin{aligned}
ff_1+2\delta\tau f_2
+2\delta\chi(\kappa+4\tau^2)f\nu\mu&=0,\\
2\delta\tau f_1-3\varepsilon f f_2&=0.
\end{aligned}}
\end{equation}
\end{proposition}

\begin{proof}
Insert \eqref{eq:gradf-unified}, \eqref{eq:Agradf-unified} and
$T=\mu e_1$ into \eqref{eq:LBCV-biconservative} and compare the
$e_1$- and $e_2$-components:
\[
\chi\bigl(ff_1+2\delta\tau f_2\bigr)+2\delta(\kappa+4\tau^2)f\nu\mu=0,
\qquad
\chi\bigl(2\delta\tau f_1-3\varepsilon ff_2\bigr)=0.
\]
Multiplying by $\chi$ gives \eqref{eq:helix-BC-system}.
\end{proof}

We now  use the compatibility conditions. In dimension three, the curvature expression of
\cite[Proposition~2.6]{CalvarusoPellegrino2025} gives
\[
\Rbar(X,Y)\eta
=\delta(\kappa+4\tau^2)\nu
\bigl(g(X,T)Y-g(Y,T)X\bigr)
\]
for tangent vectors $X,Y$.  Hence the Codazzi equation is
\begin{equation}\label{eq:Codazzi}
(\nabla_XA)Y-(\nabla_YA)X
=\delta(\kappa+4\tau^2)\nu
\bigl(g(Y,T)X-g(X,T)Y\bigr).
\end{equation}

This is the Lorentzian analogue of the Gauss--Codazzi reduction used in
Proposition~3.2 of \cite{MontaldoOnnisPassamani2017}.  For $\kappa=0$
see also Proposition~3.3 of \cite{Pellegrino2026}.

If $\nu$ is constant, so are $\mu$ and $\chi$.  From
\eqref{eq:nablaT} and \eqref{eq:shape-unified}, we obtain
\begin{align}
\nabla_{e_1}e_1&=\frac{2\varepsilon\delta\nu\tau}{\mu}e_2,
&\nabla_{e_1}e_2&=\frac{2\delta\nu\tau}{\mu}e_1,
\label{eq:connection1}\\
\nabla_{e_2}e_1&=\frac{\varepsilon\nu f}{\mu}e_2,
&\nabla_{e_2}e_2&=\frac{\nu f}{\mu}e_1.
\label{eq:connection2}
\end{align}
Indeed, since $\mu$ is constant, \eqref{eq:nablaT} gives
$\nabla_Xe_1=(\varepsilon\nu/\mu)(AX+\delta\tau JX)$, while
$\nabla_Xe_2=J\nabla_Xe_1$ because $J$ is parallel; it remains to use
\eqref{eq:shape-unified}, $Je_1=e_2$ and $Je_2=\varepsilon e_1$.
Using \eqref{eq:shape-unified} and
\eqref{eq:connection1}--\eqref{eq:connection2} one then finds
\[
(\nabla_{e_1}A)e_2=\frac{2\delta\nu\tau f}{\mu}\,e_1
+\Bigl(f_1-\frac{4\nu\tau^2}{\mu}\Bigr)e_2,
\qquad
(\nabla_{e_2}A)e_1=\frac{2\delta\nu\tau f}{\mu}\,e_1
-\frac{\varepsilon\nu f^2}{\mu}\,e_2,
\]
while the right-hand side of \eqref{eq:Codazzi} with $X=e_1$, $Y=e_2$
is $-\delta\chi(\kappa+4\tau^2)\nu\mu\,e_2$. Comparing the
$e_2$-components gives
\begin{equation}\label{eq:f1-Codazzi}
 {
f_1=\frac{\nu}{\mu}
\left(4\tau^2-\varepsilon f^2
-\delta\chi(\kappa+4\tau^2)\mu^2\right).}
\end{equation}

\begin{lemma}\label{lem:helix-CMC}
Let $M^2\hookrightarrow L^3_1(\kappa,\tau)$ be a biconservative
constant-angle non-degenerate surface. On any connected open set where
$T$ is non-null, $f$ is constant.
\end{lemma}

\begin{proof}
The strategy is the Lorentzian version of the polynomial argument in
Proposition~4.2 of \cite{MontaldoOnnisPassamani2017}.
If $\nu=0$, equation \eqref{eq:f1-Codazzi} gives $f_1=0$, and
the second equation of \eqref{eq:helix-BC-system} gives $ff_2=0$.
Thus $d(f^2)=0$, so $f$ is constant on the connected open set.

Assume now $\nu\neq0$. Multiply the first equation of
\eqref{eq:helix-BC-system} by $3\varepsilon f$ and the second by
$2\delta\tau$, then add (the terms in $f_2$ cancel) and multiply by $\varepsilon$ to obtain
\begin{equation}\label{eq:eliminate-f2}
(3f^2+4\varepsilon\tau^2)f_1
+6\delta\chi(\kappa+4\tau^2)f^2\nu\mu=0.
\end{equation}
Using \eqref{eq:f1-Codazzi} in \eqref{eq:eliminate-f2}, and dividing
only by the nonzero constant $\nu/\mu$, gives
\begin{align}
0={}&(3f^2+4\varepsilon\tau^2)
\left(4\tau^2-\varepsilon f^2
-\delta\chi(\kappa+4\tau^2)\mu^2\right)
\notag\\
&\quad
+6\delta\chi(\kappa+4\tau^2)f^2\mu^2.
\label{eq:polynomial-f}
\end{align}
Expanding, \eqref{eq:polynomial-f} reads
\[
-3\varepsilon f^4+\bigl(8\tau^2+3\delta\chi(\kappa+4\tau^2)\mu^2\bigr)f^2
+4\varepsilon\tau^2\bigl(4\tau^2-\delta\chi(\kappa+4\tau^2)\mu^2\bigr)=0 .
\]
This is a nonzero polynomial equation in $f^2$ with constant
coefficients, since its leading coefficient is $-3\varepsilon$ for every
$\kappa,\tau$. Hence $f^2$ takes only finitely many values and, being
continuous on a connected open set, it is constant; therefore $f$ is
constant.
\end{proof}

\subsection{Proof of Proposition~\ref{prop:CMC-Hopf}}

\begin{proof}
This follows the same geometric mechanism as Proposition~4.3 of
\cite{MontaldoOnnisPassamani2017}, with the causal signs carried by
$\varepsilon$ and $\delta$.
Lemma~\ref{lem:exceptional-T}(c) gives $T=E_3$ and $\nu=0$
everywhere. Hence $E_3$ is tangent to $M$, and $M$ is locally the inverse
image of a curve in the base. Its horizontal tangent line is non-null
because $TM$ is non-degenerate and contains the non-null field $E_3$.

Let $e_1=E_3$ and let $e_2=Je_1$ be the horizontal unit tangent lift of
the base curve.  Then, by \eqref{eq:adapted-signs} with $\chi=\delta$,
\[
g(e_2,e_2)=-\varepsilon\delta.
\]
Let $\gamma$ be the base curve, parametrized so that its horizontal
lift has unit tangent $e_2$ (thus $\gamma'$ has norm $-\varepsilon\delta$),
and let $N$ be the unit normal of $\gamma$ whose horizontal lift is
$\eta$.  Throughout, the signed geodesic curvature of $\gamma$ is defined by
\begin{equation}\label{eq:kg-convention}
k_g=g_B(\nabla^B_{\gamma'}\gamma',N),
\end{equation}
without normalizing by the causal characters of $\gamma'$ and $N$
(with the more common normalization one would get an extra factor
$\varepsilon$).  Since $\eta$ is horizontal, the submersion formulas give
\[
k_g=g(\nablabar_{e_2}e_2,\eta)=g(Ae_2,e_2)=g(e_2,e_2)\,f=-\varepsilon\delta\,f,
\]
where the third equality holds because
$f=g(Ae_1,e_1)/g(e_1,e_1)+g(Ae_2,e_2)/g(e_2,e_2)$ and
$g(Ae_1,e_1)=g(\eta,\nablabar_{E_3}E_3)=0$, the fibers being geodesics
by \eqref{eq:nablaE3}.
Thus $k_g$ is constant.
\end{proof}

\subsection{Proof of Theorem~\ref{thm:helix-equivalence}}

\begin{proof}
Suppose $\nu$ is constant. If $g(T,T)=\delta-\varepsilon\nu^2$ is nonzero,
then Lemma~\ref{lem:helix-CMC} gives constant $f$. If $g(T,T)=0$, then
Lemma~\ref{lem:exceptional-T}(b) gives $f^2=4\tau^2$ wherever $T\neq0$.
On the interior of the zero set of $T$, part (a) gives $\tau=f=0$.
The open set $\{T\neq0\}$ and the interior of $\{T=0\}$ have dense
union, so $f^2=4\tau^2$ everywhere by
continuity. Connectedness gives constant $f$.

Under the additional hypotheses of the equivalence, $(1)$ therefore
implies $(2)$. Proposition~\ref{prop:CMC-Hopf} gives
$(2)\Rightarrow(3)$. Finally, $E_3$ is tangent to a Hopf tube, so $\nu=0$,
which proves $(3)\Rightarrow(1)$.
\end{proof}

\begin{remark}\label{rem:spaceform}
If $\kappa+4\tau^2=0$, then $Q$ is proportional to the identity and
$\Ric(\eta)^\top=0$.  In this case every CMC non-degenerate surface is
biconservative. The constant-angle implication in
Theorem~\ref{thm:helix-equivalence} applies in this case as well.
\end{remark}

\section{Proofs for invariant surfaces}\label{sec:invariant}

\subsection{The rotational case}\label{subsec:rotational}

Assume $\delta=-1$.  Then $E_3$ is timelike and
\[
X_3=-y\partial_x+x\partial_y.
\]
The same symmetry is used in Section~5 of
\cite{MontaldoOnnisPassamani2017}; our computation differs because the
Lorentzian norm of the orbit field may change sign.  Introduce cylindrical
coordinates
\[
x=r\cos\theta,\qquad y=r\sin\theta,
\qquad r>0.
\]
Put
\[
\Lambda=1+\frac\kappa4r^2,
\qquad
\beta=1-\tau^2r^2.
\]
Since $y\,dx-x\,dy=-r^2d\theta$, the metric becomes
\begin{equation}\label{eq:cylindrical-metric}
 g_{\kappa,\tau}
=\frac{dr^2}{\Lambda^2}
+\frac{r^2\beta}{\Lambda^2}d\theta^2
+2\frac{\tau r^2}{\Lambda}d\theta\,dz-dz^2.
\end{equation}
Moreover $X_3=\partial_\theta$, and therefore
\begin{equation}\label{eq:X3-norm}
 {g(X_3,X_3)=\frac{r^2}{\Lambda^2}(1-\tau^2r^2)
=\frac{r^2\beta}{\Lambda^2}.}
\end{equation}

\begin{remark}\label{rem:light-cylinder}
If $\tau\neq0$, the rotational orbits are spacelike for
$r<1/|\tau|$, null for $r=1/|\tau|$, and timelike for
$r>1/|\tau|$.  We call
\[
\mathcal C_{\mathrm{light}}=\{r=1/|\tau|\}
\]
the \emph{light cylinder}, provided $\Lambda(1/|\tau|)>0$.
Since
\[
\Lambda\Bigl(\frac1{|\tau|}\Bigr)=1+\frac{\kappa}{4\tau^2}
=\frac{\kappa+4\tau^2}{4\tau^2},
\]
this cylinder lies in $\mathcal A$ if and only if
$\kappa+4\tau^2>0$.  All radius ranges are restricted to $\Lambda>0$.
In the Riemannian BCV metric the
corresponding factor is $1+\tau^2r^2$, so the causal transition has no
Riemannian analogue.
\end{remark}

Away from $\beta=0$, the metric on the orbit space obtained by orthogonal
projection to the complement of the orbits is
\begin{equation}\label{eq:orbit-metric}
\widetilde g=\frac{dr^2}{\Lambda^2}-\frac{dz^2}{\beta}.
\end{equation}
Thus the quotient metric is Lorentzian when $\beta>0$ and Riemannian when
$\beta<0$.

A rotational surface can locally be written as
\begin{equation}\label{eq:rot-param}
\mathbf x(t,\theta)=(r(t),\theta,z(t)).
\end{equation}
The coefficients of its first fundamental form are
\begin{align}
E&=\frac{(r')^2}{\Lambda^2}-(z')^2,\notag\\
F&=\frac{\tau r^2}{\Lambda}z',\notag\\
G&=\frac{r^2\beta}{\Lambda^2}.
\label{eq:rot-FF}
\end{align}
Consequently,
\begin{equation}\label{eq:rot-det}
 {
EG-F^2
=\frac{r^2}{\Lambda^2}
\left(\frac{\beta(r')^2}{\Lambda^2}-(z')^2\right).}
\end{equation}
This formula is valid also on the light cylinder.  In particular, when
$\beta=0$ the rotational surface is still non-degenerate provided
$z'\neq0$, and is then timelike.

\begin{remark}\label{rem:quotient-only-away}
The quotient metric \eqref{eq:orbit-metric} is singular at $\beta=0$ because
the group orbits are null there.  This is a singularity of the orbit
space description, not necessarily a degeneracy of the invariant
surface itself; equation \eqref{eq:rot-det} makes this distinction
explicit.
\end{remark}

We do not use the orbit-space description to study biconservativity,
since it degenerates on the light cylinder.  Instead, as in
\cite[Section~5]{MontaldoOnnisPassamani2017}, we write the surface
equations in terms of a profile angle, but with respect to an ambient
frame adapted to the rotation.  Put
\[
R=\cos\theta\,E_1+\sin\theta\,E_2=\Lambda\partial_r,
\qquad
\Theta=-\sin\theta\,E_1+\cos\theta\,E_2
=\frac{\Lambda}{r}\partial_\theta+\tau r\,\partial_z .
\]
Then $\{R,\Theta,E_3\}$ is a pseudo-orthonormal frame with
$g(R,R)=g(\Theta,\Theta)=1$ and $g(E_3,E_3)=-1$.  Writing
\[
\psi=\frac1r-\frac{\kappa r}{4},
\]
a direct computation with the Koszul formula gives
\begin{align}
\nablabar_RR&=0,
&\nablabar_R\Theta&=\tau E_3,
&\nablabar_RE_3&=\tau\Theta,
\label{eq:rot-connection1}\\
\nablabar_\Theta R&=\psi\Theta-\tau E_3,
&\nablabar_\Theta\Theta&=-\psi R,
&\nablabar_\Theta E_3&=-\tau R,
\label{eq:rot-connection2}\\
\nablabar_{E_3}R&=\tau\Theta,
&\nablabar_{E_3}\Theta&=-\tau R,
&\nablabar_{E_3}E_3&=0.
\label{eq:rot-connection3}
\end{align}
Since $X_3=\frac{r}{\Lambda}(\Theta-\tau rE_3)$, away from the light
cylinder we put $q=\sqrt{|\beta|}$ and
\begin{equation}\label{eq:rot-UW}
U=\frac{\Theta-\tau rE_3}{q},
\qquad
W=\frac{E_3-\tau r\Theta}{q}.
\end{equation}
Then $U$ is the unit tangent to the orbits, up to orientation, and
\[
g(U,U)=\operatorname{sgn}\beta,\qquad
g(W,W)=-\operatorname{sgn}\beta,\qquad
g(U,W)=g(R,U)=g(R,W)=0 .
\]

Let $M$ be an $X_3$-invariant non-degenerate surface and choose the
unit normal equivariantly.  Then $f$ is invariant, so $U(f)=0$.  At
points with $r>0$ and $\beta\neq0$, the unit tangent field $V$ orthogonal
to $U$ lies in the plane spanned by $R$ and $W$, and it is non-null
since $M$ is non-degenerate.  Up to the orientations of $V$ and $\eta$,
we have the following three causal sectors, where we use the notation
$c=\cos\sigma$, $s_0=\sin\sigma$, $C=\cosh\sigma$, $S=\sinh\sigma$ for a
locally defined smooth function $\sigma$ on $M$:
\begin{center}
\small
\renewcommand{\arraystretch}{1.25}
\begin{tabular}{c|c|c|c}
sector & $V$ & $\eta$ & $(\Phi,\Psi)$\\ \hline
$\beta<0$ & $cR+s_0W$ & $s_0R-cW$ & $(s_0,c)$\\
$\beta>0$, $M$ timelike & $SR+CW$ & $CR+SW$ & $(C,S)$\\
$\beta>0$, $M$ spacelike & $CR+SW$ & $SR+CW$ & $(S,C)$
\end{tabular}
\end{center}
In the first row $M$ is necessarily timelike, because the orbits are
timelike and the plane spanned by $R,W$ is positive definite.

Write $\dot{h}=V(h)$ for a function $h$ on $M$ and let
\[
\Bcal=2A(\grad f)+f\grad f-2(\kappa+4\tau^2)f\nu T
\]
be the left-hand side of
\eqref{eq:LBCV-biconservative} for $\delta=-1$. Using
\eqref{eq:rot-connection1}--\eqref{eq:rot-connection3}, a direct
calculation gives, in every row of the table (see
Appendix~\ref{app:sectors} for the data of each row),
\begin{align}
V(r)&=\Lambda\Psi,
&V(\Phi)&=\Psi\,\dot\sigma,
\label{eq:rot-kinematics}\\
f&=-\dot\sigma-\psi\Phi,
&g(AV,U)&=g(V,V)\,\frac{\tau(\kappa+4\tau^2)\,r^2}{4\beta}.
\label{eq:rot-mean}
\end{align}
The first identity holds because $R=\Lambda\partial_r$,
$\Theta(r)=E_3(r)=0$, and the $R$-component of $V$ is $\Psi$; the second
one is clear from the table. Moreover, $g(T,U)=g(E_3,U)$ and, in every
row (see \eqref{eq:app-E3}),
\[
\nu\,g(E_3,U)=-\frac{\tau r\Psi}{\beta}.
\]
Since $U(f)=0$, we have $\grad f=g(V,V)\dot f\,V$, and therefore
\begin{equation}\label{eq:rot-component-U}
\begin{aligned}
g(\Bcal,U)&=2g(V,V)\dot f\,g(AV,U)-2(\kappa+4\tau^2)f\nu\,g(E_3,U)\\
&=\frac{\tau(\kappa+4\tau^2) r^2}{2\beta}\,\dot f
+\frac{2\tau(\kappa+4\tau^2) r}{\beta}\,f\Psi
=\frac{\tau(\kappa+4\tau^2) r}{2\beta}
\bigl(r\dot f+4f\Psi\bigr).
\end{aligned}
\end{equation}
When $r\dot f+4f\Psi=0$, the other component becomes (see
Appendix~\ref{app:components})
\begin{equation}\label{eq:rot-component-V}
g(\Bcal,V)=-\frac{4f\Psi}{r^2}(3rf+2\Phi).
\end{equation}
Since $\tau(\kappa+4\tau^2)\neq0$, on an open set where $r>0$ and
$\beta\neq0$ the biconservative equation is therefore equivalent to
\begin{equation}\label{eq:rot-reduced}
r\dot f+4f\Psi=0,\qquad f\Psi(3rf+2\Phi)=0.
\end{equation}
Comparing with \eqref{eq:boost-kinematics}--\eqref{eq:boost-component-V}
below, these are exactly the equations of the boost case with $\alpha=1$.
The following elementary lemma shows that they force $f$ to be constant,
and it will be used in both cases.

\begin{lemma}\label{lem:key-ODE}
Let $\alpha\in\{1,-1\}$, $\Lambda_\alpha=1+\alpha\kappa r^2/4$ and
$\psi_\alpha=1/r-\alpha\kappa r/4$.  Let $(\Phi,\Psi)$ be one of the
pairs $(\sin\sigma,\cos\sigma)$, $(\cosh\sigma,\sinh\sigma)$,
$(\sinh\sigma,\cosh\sigma)$, and suppose that, on an open set of $M$,
the functions $r>0$, $\sigma$ and $f$ satisfy
\[
V(r)=\Lambda_\alpha\Psi,\qquad
f=-\dot\sigma-\psi_\alpha\Phi,\qquad
r\dot f+4f\Psi=0,\qquad
f\Psi(3rf+2\Phi)=0 .
\]
Then $\dot f=0$ on that open set.
\end{lemma}

\begin{proof}
In all three cases $V(\Phi)=\Psi\dot\sigma$.  Suppose $\dot f\neq0$ on
a nonempty open subset.  There, the third equation gives $f\Psi\neq0$,
so the fourth equation yields
\begin{equation}\label{eq:key-f-algebraic}
f=-\frac{2\Phi}{3r},
\end{equation}
and in particular $\Phi\neq0$.  Combining \eqref{eq:key-f-algebraic}
with the expression of $f$ gives
\[
\dot\sigma=\Phi\left(-\frac1{3r}+\alpha\frac{\kappa r}{4}\right).
\]
Differentiating \eqref{eq:key-f-algebraic} along $V$ and using
$V(r)=\Lambda_\alpha\Psi$ and $V(\Phi)=\Psi\dot\sigma$, we find
\begin{equation}\label{eq:key-fprime-first}
\dot f=-\frac{2}{3}\Bigl(\frac{\Psi\dot\sigma}{r}
-\frac{\Phi\Lambda_\alpha\Psi}{r^2}\Bigr)
=\frac{8\Phi\Psi}{9r^2}.
\end{equation}
On the other hand, substituting \eqref{eq:key-f-algebraic} into
$r\dot f+4f\Psi=0$ gives
\begin{equation}\label{eq:key-fprime-second}
\dot f=\frac{8\Phi\Psi}{3r^2}.
\end{equation}
Since $\Phi\Psi\neq0$, \eqref{eq:key-fprime-first} and
\eqref{eq:key-fprime-second} are incompatible.
\end{proof}

\subsection{Proof of Theorem~\ref{thm:rotational}}

\begin{proof}
We first prove that $f$ is constant.  Suppose not.  Then the open set
\[
\mathcal U=\{p\in M:df_p\neq0\}
\]
is nonempty.  Since the axis $r=0$ is one-dimensional, $\mathcal U$
contains points with $r>0$.  If one of them satisfies $\beta\neq0$,
then on a connected neighborhood of it the surface lies in one of the
three sectors of the table, $\dot f\neq0$ there (because $U(f)=0$), and
\eqref{eq:rot-reduced} together with Lemma~\ref{lem:key-ODE} (with
$\alpha=1$) gives a contradiction.  Otherwise a nonempty open subset of
$\mathcal U$ is contained in the light cylinder $r=1/|\tau|$, so it is an
open part of that Hopf cylinder, which has constant mean curvature (see
below); this contradicts $df\neq0$.  Hence $f$ is constant.

Assume now that $M$ is non-minimal and biconservative.  Then $f$ is a
nonzero constant, Lemma~\ref{lem:exceptional-T}(c) gives $T\neq0$ and
$\nu=0$ everywhere, and by Proposition~\ref{prop:CMC-Hopf}, $M$ is
locally a Hopf tube.  Hence $E_3$ is tangent to $M$ and the projection
$\pi(M)$ is a curve in the Riemannian base.  Since $M$ is also
$X_3$-invariant, this base curve is invariant under circular rotations.
It cannot pass through the origin: otherwise its tangent line at
the origin would be invariant under all rotations, which is impossible.  Locally it is therefore an orbit of the
rotation group, that is, a circle $r=r_0$.  Thus $M$ is locally an open
part of the circular Hopf cylinder $\pi^{-1}(\{r=r_0\})$.

Conversely, the surface $r=r_0$ is the Hopf tube over a circle in the
base.  Such a circle has constant geodesic curvature.  Hence the Hopf
tube has constant mean curvature and $\nu=0$.  By
\eqref{eq:RicciTangential}, $\Ric(\eta)^\top=0$, so
\eqref{eq:general-biconservative} is satisfied.
For the outward unit normal $\eta=\Lambda\partial_r=R$, the vectors
$\Theta$ and $E_3$ are tangent to the cylinder, and
\eqref{eq:rot-connection2}--\eqref{eq:rot-connection3} give
\[
A\Theta=-\nablabar_\Theta R=-\psi\Theta+\tau E_3,
\qquad
AE_3=-\nablabar_{E_3}R=-\tau\Theta .
\]
Taking the trace in the pseudo-orthonormal frame $(\Theta,E_3)$, which
is also defined at the light radius, we get
\[
f=\frac{g(A\Theta,\Theta)}{g(\Theta,\Theta)}+\frac{g(AE_3,E_3)}{g(E_3,E_3)}
=-\psi(r_0)=-\left(\frac1{r_0}-\frac{\kappa r_0}{4}\right).
\]
Thus the non-minimality hypothesis excludes $r_0=2/\sqrt\kappa$
when $\kappa>0$.
\end{proof}

\begin{remark}\label{rem:compare-MOP}
Theorem~5.3 of \cite{MontaldoOnnisPassamani2017} assumes $f\neq0$ at
every point and that the angle function takes values in $(0,\pi)$.
Neither assumption is needed in Theorem~\ref{thm:rotational}: the
reduced system \eqref{eq:rot-reduced} is obtained without dividing by
$f$ or by $\nu$, and the non-generic loci (the axis and the light
cylinder) are handled separately.
\end{remark}

\subsection{Causal character of the circular Hopf cylinders}

Whenever it lies in the ambient domain, the light cylinder is not a
singular surface.  In fact the circular Hopf cylinders are timelike for every
$r_0>0$ with $\Lambda(r_0)>0$.

\begin{corollary}\label{cor:cylinders-timelike}
Every circular Hopf cylinder $r=r_0>0$ with $\Lambda(r_0)>0$ is
timelike.  This includes the light cylinder $r_0=1/|\tau|$ whenever
$\tau\neq0$ and $\kappa+4\tau^2>0$.
\end{corollary}

\begin{proof}
Using $(\theta,z)$ as coordinates on $r=r_0$,
\eqref{eq:cylindrical-metric} gives the induced metric
\[
g_M=\frac{r_0^2(1-\tau^2r_0^2)}{\Lambda(r_0)^2}\,d\theta^2
+2\frac{\tau r_0^2}{\Lambda(r_0)}\,d\theta\,dz-dz^2,
\]
whose determinant is
\[
\det g_M
=-\frac{r_0^2(1-\tau^2r_0^2)}{\Lambda(r_0)^2}-\frac{\tau^2r_0^4}{\Lambda(r_0)^2}
=-\frac{r_0^2}{\Lambda(r_0)^2}<0.
\]
Thus the induced metric is Lorentzian for every $r_0>0$ with
$\Lambda(r_0)>0$.  At $r_0=1/|\tau|$, when this radius lies in the
domain, the vector $X_3$ itself is null, but the tangent plane
spanned by $X_3$ and $E_3$ is non-degenerate.
\end{proof}

\begin{remark}[Comparison with the Riemannian case]\label{rem:Riemannian-comparison}
In the Riemannian BCV spaces the norm of the rotation generator contains
$1+\tau^2r^2$ and is therefore always positive.  In the Lorentzian
setting the factor $1-\tau^2r^2$ produces a causal transition of the
orbits.  Nevertheless every circular Hopf cylinder in the domain is timelike. At the light
cylinder, which lies in the domain when $\kappa+4\tau^2>0$, the radial-normal
mean curvature function is $f=-|\tau|+\kappa/(4|\tau|)$.
The light cylinder is minimal exactly when $\kappa=4\tau^2$.
\end{remark}

\subsection{The boost case}\label{subsec:boost}

Assume now that $\delta=1$. The metric, connection and shape
computations below apply for all $\kappa,\tau$. The rigidity argument
uses $\tau(\kappa+4\tau^2)\neq0$. The Killing field
\[
X_3=y\partial_x+x\partial_y
\]
generates Lorentz boosts in the $(x,y)$-plane.  It is convenient to put
\[
\rho=x^2-y^2.
\]
A direct calculation from \eqref{eq:LBCVmetric} gives
\begin{equation}\label{eq:boost-norm-general}
 {
 g(X_3,X_3)
 =\frac{\rho(\tau^2\rho-1)}{\Lambda^2}.}
\end{equation}
Hence the boost field has zero norm on the cone $\rho=0$ (and vanishes
on the axis $x=y=0$).  The additional null-orbit
hyperbola $\rho=1/\tau^2$ belongs to $\mathcal A$ precisely when
$\kappa+4\tau^2>0$.

We now prove Theorem~\ref{thm:boost-rigidity}.  The
proof is local and is carried out separately in the two regions
\[
\Omega_+=\{x^2-y^2>0\},\qquad
\Omega_-=\{y^2-x^2>0\}.
\]
For $\alpha\in\{1,-1\}$ set
\begin{equation}\label{eq:boost-lambda-psi}
\Lambda_\alpha=1+\alpha\frac{\kappa r^2}{4},
\qquad
\psi_\alpha=\frac1r-\alpha\frac{\kappa r}{4}.
\end{equation}
Thus $\alpha=1$ corresponds to $\Omega_+$ and $\alpha=-1$ to
$\Omega_-$.

On the component of $\Omega_+$ with $x>0$ we use
\[
x=r\cosh\theta,\qquad y=r\sinh\theta,
\]
and define
\[
R=\cosh\theta\,E_1+\sinh\theta\,E_2,
\qquad
\Theta=\sinh\theta\,E_1+\cosh\theta\,E_2.
\]
Then
\[
g(R,R)=1,\qquad g(\Theta,\Theta)=-1,
\]
and the metric takes the form
\begin{equation}\label{eq:boost-metric-plus}
 g_{\kappa,\tau}
 =\frac{dr^2}{\Lambda_+^2}
 +\frac{r^2(\tau^2r^2-1)}{\Lambda_+^2}\,d\theta^2
 -2\frac{\tau r^2}{\Lambda_+}\,d\theta\,dz+dz^2.
\end{equation}
In particular,
\begin{equation}\label{eq:boost-norm-plus}
 g(X_3,X_3)
 =\frac{r^2(\tau^2r^2-1)}{\Lambda_+^2}.
\end{equation}
Thus in $\Omega_+$ the boost orbits are timelike for
$r<1/|\tau|$, null for $r=1/|\tau|$, and spacelike for
$r>1/|\tau|$, always subject to $\Lambda_+(r)>0$.

On the component of $\Omega_-$ with $y>0$ we use instead
\[
x=r\sinh\theta,\qquad y=r\cosh\theta,
\]
and set
\[
R=\sinh\theta\,E_1+\cosh\theta\,E_2,
\qquad
\Theta=\cosh\theta\,E_1+\sinh\theta\,E_2.
\]
Now
\[
g(R,R)=-1,\qquad g(\Theta,\Theta)=1,
\]
and
\begin{equation}\label{eq:boost-metric-minus}
 g_{\kappa,\tau}
 =-\frac{dr^2}{\Lambda_-^2}
 +\frac{r^2(1+\tau^2r^2)}{\Lambda_-^2}\,d\theta^2
 +2\frac{\tau r^2}{\Lambda_-}\,d\theta\,dz+dz^2.
\end{equation}
Consequently,
\begin{equation}\label{eq:boost-norm-minus}
 g(X_3,X_3)
 =\frac{r^2(1+\tau^2r^2)}{\Lambda_-^2}>0,
\end{equation}
so the boost orbits are always spacelike in $\Omega_-$.
The remaining components of $\Omega_+$ and $\Omega_-$ are obtained by
the isometry $(x,y,z)\mapsto(-x,-y,z)$, which preserves the boost action.
Thus these computations cover all hyperbolic regions.

The following connection formulas will be used repeatedly.  They follow
directly from the Koszul formula and the ambient frame; their underlying
ambient connection is the one described in Section~2 of
\cite{CalvarusoPellegrino2025}.  For the special case $\kappa=0$, the
corresponding connection coefficients are displayed in equation~(2.5) of
\cite{Pellegrino2026}.  We record them here because the boost-adapted
frame is used in the present argument.  In both regions, with
$\alpha=1$ on $\Omega_+$ and $\alpha=-1$ on $\Omega_-$,
\begin{align}
\nablabar_RR&=0,
&\nablabar_R\Theta&=\alpha\tau E_3,
&\nablabar_RE_3&=\tau\Theta,
\label{eq:boost-connection1}\\
\nablabar_\Theta R&=\psi_\alpha\Theta-\alpha\tau E_3,
&\nablabar_\Theta\Theta&=\psi_\alpha R,
&\nablabar_\Theta E_3&=\tau R,
\label{eq:boost-connection2}\\
\nablabar_{E_3}R&=\tau\Theta,
&\nablabar_{E_3}\Theta&=\tau R,
&\nablabar_{E_3}E_3&=0.
\label{eq:boost-connection3}
\end{align}

Away from the null boost orbits put
\begin{equation}\label{eq:boost-Dq}
D_\alpha=\tau^2r^2-\alpha,
\qquad
q=\sqrt{|D_\alpha|},
\end{equation}
and define
\begin{equation}\label{eq:boost-UW}
U=\frac{\Theta-\alpha\tau rE_3}{q},
\qquad
W=\frac{E_3-\tau r\Theta}{q}.
\end{equation}
The field $U$ is the unit tangent to the boost orbit, up to orientation,
and
\begin{equation}\label{eq:boost-UW-norms}
 g(U,U)=\operatorname{sgn}D_\alpha,
 \qquad
 g(W,W)=-\alpha\operatorname{sgn}D_\alpha,
 \qquad
 g(U,W)=0.
\end{equation}
Moreover $R$ is orthogonal to both $U$ and $W$.

Let $M$ be a boost-invariant non-degenerate surface.  Locally choose the
unit normal equivariantly with respect to the connected boost action.
Then the mean curvature function is invariant, so $U(f)=0$.  On an open
set on which $df\neq0$, choose the unit tangent field $V$, orthogonal to
$U$, so that
\[
\dot f:=V(f)\neq0.
\]
We now list the five possible causal sectors.  For brevity write
\[
c=\cos\sigma,\quad s_0=\sin\sigma,
\qquad
C=\cosh\sigma,\quad S=\sinh\sigma.
\]
The normal orientations in the following list are chosen so that the
mean curvature formula has the same sign in every case.
\begin{center}
\small
\renewcommand{\arraystretch}{1.25}
\begin{tabular}{c|c|c|c}
sector & $V$ & $\eta$ & $(\Phi,\Psi)$\\ \hline
$\Omega_+$, $D_+<0$ & $cR+s_0W$ & $s_0R-cW$ & $(s_0,c)$\\
$\Omega_+$, $D_+>0$, $M$ timelike & $SR+CW$ & $CR+SW$ & $(C,S)$\\
$\Omega_+$, $D_+>0$, $M$ spacelike & $CR+SW$ & $SR+CW$ & $(S,C)$\\
$\Omega_-$, $M$ spacelike & $SR+CW$ & $CR+SW$ & $(C,S)$\\
$\Omega_-$, $M$ timelike & $CR+SW$ & $SR+CW$ & $(S,C)$
\end{tabular}
\end{center}
In the first row $M$ is necessarily timelike, because the boost orbit is
timelike and the orthogonal two-plane spanned by $R,W$ is positive
definite.

Using \eqref{eq:boost-connection1}--\eqref{eq:boost-connection3}, a direct
calculation gives, in every row of the table (see
Appendix~\ref{app:sectors}),
\begin{align}
V(r)&=\Lambda_\alpha\Psi,
&V(\Phi)&=\Psi\,\dot\sigma,
\label{eq:boost-kinematics}\\
f&=-\dot\sigma-\psi_\alpha\Phi,
\label{eq:boost-mean}\\
g(AV,U)&=
\frac{\alpha\varepsilon\tau(\kappa+4\tau^2)\,r^2}{4q^2},
\label{eq:boost-mixed}
\end{align}
where $\varepsilon=g(\eta,\eta)$.
To make the causal signs in the reduction explicit, let $\Bcal$ denote
the left-hand side of \eqref{eq:LBCV-biconservative}.  Since $\delta=1$,
\[
\Bcal=2A(\grad f)+f\grad f+2(\kappa+4\tau^2)f\nu T.
\]
In each row, $\grad f=g(V,V)\dot f\,V$, $g(T,U)=g(E_3,U)$ and, by
\eqref{eq:boost-UW-norms} and the table (see
\eqref{eq:app-mixed}--\eqref{eq:app-E3}),
\[
g(V,V)\,g(AV,U)=-\frac{\alpha\tau(\kappa+4\tau^2)r^2}{4D_\alpha},
\qquad
\nu\,g(E_3,U)=-\frac{\alpha\tau r\Psi}{D_\alpha}.
\]
Hence
\begin{equation}\label{eq:boost-component-U}
\begin{aligned}
g(\Bcal,U)&=2g(V,V)\dot f\,g(AV,U)+2(\kappa+4\tau^2)f\nu\,g(E_3,U)\\
&=-\frac{\alpha\tau(\kappa+4\tau^2) r}{2D_\alpha}
\bigl(r\dot f+4f\Psi\bigr).
\end{aligned}
\end{equation}
After imposing $r\dot f+4f\Psi=0$, the other component becomes (see
Appendix~\ref{app:components})
\begin{equation}\label{eq:boost-component-V}
g(\Bcal,V)=-\frac{4f\Psi}{r^2}(3rf+2\Phi).
\end{equation}
The coefficient in \eqref{eq:boost-component-U} is nonzero on the
region under consideration because $r>0$, $D_\alpha\neq0$ and
$\tau(\kappa+4\tau^2)\neq0$.

A complete derivation of these formulas in the first row of the table
is given in Appendix~\ref{app:worked}. Thus, on any open set where
$\dot f\neq0$, the biconservative equation implies
\begin{equation}\label{eq:boost-reduced1}
 {r\dot f+4f\Psi=0,}
\end{equation}
and
\begin{equation}\label{eq:boost-reduced2}
 {f\Psi(3rf+2\Phi)=0.}
\end{equation}
Together with \eqref{eq:boost-kinematics} and \eqref{eq:boost-mean},
these are exactly the hypotheses of Lemma~\ref{lem:key-ODE}, which
therefore gives $\dot f=0$, contradicting $\dot f\neq0$.  This provides
the local contradiction needed for the boost-rigidity theorem.

\subsection{Proof of Theorem~\ref{thm:boost-rigidity}}

\begin{proof}
Suppose that $f$ is not constant.  Then the open set
\[
\mathcal U=\{p\in M:df_p\neq0\}
\]
is nonempty.  If a point of $\mathcal U$ has a non-null boost orbit,
the preceding calculation applies on a smaller connected neighborhood
and, by Lemma~\ref{lem:key-ODE}, gives a contradiction.

It remains to exclude the possibility that an open subset of
$\mathcal U$ is contained in the null-orbit locus.  By
\eqref{eq:boost-norm-general}, this locus is the union of
\[
x^2-y^2=0
\qquad\text{and}\qquad
x^2-y^2=\frac1{\tau^2}.
\]
A sufficiently small connected open subset of $\mathcal U$ contained
in this union must lie in one of its two level sets, by continuity of
$x^2-y^2$.  The axis $x=y=0$ cannot contain an open surface patch,
since it is one-dimensional.  An invariant surface contained in the nonzero null cone $x^2-y^2=0$
is degenerate: the null field $X_3$ is tangent to it and is orthogonal
to the vertical field $E_3$, which supplies the second tangent
direction.  On the other hand, an invariant surface contained in
$x^2-y^2=1/\tau^2$, when this level lies in $\mathcal A$, is locally the Hopf tube over the corresponding
boost orbit.  That orbit has constant geodesic curvature in the base,
so the Hopf tube has constant mean curvature.  Neither possibility can
contain an open subset of $\mathcal U$.  Therefore $f$ must be constant.
\end{proof}

\subsection{Proof of Corollary~\ref{cor:boost-hopf}}

\begin{proof}
By Theorem~\ref{thm:boost-rigidity}, $f$ is constant and, by
non-minimality, nonzero.  Lemma~\ref{lem:exceptional-T}(c) gives $T\neq0$
and $\nu=0$ everywhere.  Proposition~\ref{prop:CMC-Hopf} therefore
implies that $M$ is locally a Hopf tube over a non-null base curve.

We now exclude intersections with the null cone; excluding only open
patches contained in it would not suffice.  At a point of
$x^2-y^2=0$ with $(x,y)\neq(0,0)$, the independent tangent vectors
$X_3$ and $E_3$ satisfy
\[
g(X_3,X_3)=g(X_3,E_3)=0.
\]
They would span a degenerate tangent plane, a contradiction.
At a point on the axis, boost invariance makes the tangent plane
invariant under the differential of the boost action.  Since $E_3$
is tangent, its orthogonal complement within that plane is an
invariant horizontal line.  The only invariant horizontal lines are
$\mathbb R(\partial_x+\partial_y)$ and
$\mathbb R(\partial_x-\partial_y)$, both null.  This again contradicts
non-degeneracy.  Thus $M$ does not meet the null cone.

Away from the cone, boost invariance forces the base curve to be a
boost orbit.  Up to $(x,y,z)\mapsto(-x,-y,z)$, this gives
\eqref{eq:boost-cylinder-plus} or \eqref{eq:boost-cylinder-minus}.
For the radial normal $\eta=R$, their mean curvature functions are
$f=-\psi_\pm(r_0)$; indeed, \eqref{eq:boost-connection2}--\eqref{eq:boost-connection3}
give $A\Theta=-\psi_\alpha\Theta+\alpha\tau E_3$ and $AE_3=-\tau\Theta$,
and one takes the trace in the frame $(\Theta,E_3)$ as in the proof of
Theorem~\ref{thm:rotational}.  Hence the non-minimal members are exactly those
with $\psi_\pm(r_0)\neq0$.  Conversely, each such tube is CMC and has
$\nu=0$, so it satisfies \eqref{eq:LBCV-biconservative}.

For \eqref{eq:boost-cylinder-plus}, \eqref{eq:boost-metric-plus} gives
the induced metric in the coordinates $(\theta,z)$,
\[
\frac{r_0^2(\tau^2r_0^2-1)}{\Lambda_+(r_0)^2}\,d\theta^2
-2\frac{\tau r_0^2}{\Lambda_+(r_0)}\,d\theta\,dz+dz^2,
\qquad\text{with determinant}\quad
-\frac{r_0^2}{\Lambda_+(r_0)^2}<0,
\]
so the surface is timelike.  For \eqref{eq:boost-cylinder-minus},
\eqref{eq:boost-metric-minus} gives
\[
\frac{r_0^2(1+\tau^2r_0^2)}{\Lambda_-(r_0)^2}\,d\theta^2
+2\frac{\tau r_0^2}{\Lambda_-(r_0)}\,d\theta\,dz+dz^2,
\qquad\text{with determinant}\quad
\frac{r_0^2}{\Lambda_-(r_0)^2}>0;
\]
since $g(\partial_z,\partial_z)=1$, the induced metric is positive
definite and the surface is spacelike.
\end{proof}

\begin{remark}[A second null-orbit phenomenon]\label{rem:boost-null}
The family \eqref{eq:boost-cylinder-plus} remains non-degenerate when
$r_0=1/|\tau|$, provided $\kappa+4\tau^2>0$, even though the boost
generator itself is null there.
Indeed its induced determinant is still
$-r_0^2/\Lambda_+(r_0)^2$. Its radial-normal mean curvature function
equals $-|\tau|+\kappa/(4|\tau|)$, so it is minimal precisely for
$\kappa=4\tau^2$. Thus, as in the circular rotational case,
a null symmetry orbit does not force the invariant surface to be
degenerate.  By contrast, an invariant surface contained in the null
cone $x^2-y^2=0$ is degenerate.  This distinction is a specifically
Lorentzian feature with no Riemannian BCV analogue.
\end{remark}

\subsection{Sharpness of the parameter assumptions}\label{subsec:sharpness}

\begin{proposition}\label{prop:invariant-sharpness}
For each of the rotational and boost actions, there are local
non-degenerate invariant biconservative surfaces with nonconstant
mean curvature if $\tau=0$, $\kappa\neq0$, or if $\tau\neq0$,
$\kappa+4\tau^2=0$.
\end{proposition}

\begin{proof}
Work on a regular sector with $r>0$ and non-null symmetry orbits.
Use $\alpha=1$ for rotations and $\alpha=\pm1$ for the boost sectors,
with the notation of Appendix~\ref{app:sectors}; the dot denotes the
derivative along the unit field $V$ transverse to the symmetry orbits.
In every sector
\[
\dot r=\Lambda_\alpha\Psi,\qquad
\dot\sigma=-f-\psi_\alpha\Phi,
\]
and, by \eqref{eq:app-BU}--\eqref{eq:app-BV}, the biconservative
equation is equivalent to
\[
\frac{\alpha\tau(\kappa+4\tau^2)r}{2D_\alpha}\bigl(r\dot f+4f\Psi\bigr)=0,
\qquad
\dot f\Bigl(3f+\frac{2\Phi(2\tau^2r-\alpha\psi_\alpha)}{D_\alpha}\Bigr)
+\frac{2(\kappa+4\tau^2)f\Phi\Psi}{D_\alpha}=0 .
\]

\emph{(i) The case $\tau=0$, $\kappa\neq0$.} Then $D_\alpha=-\alpha$,
the first equation is trivially satisfied, and the second one becomes
\begin{equation}\label{eq:product-invariant-BC}
(3f+2\psi_\alpha\Phi)\dot f-2\alpha\kappa f\Phi\Psi=0.
\end{equation}
Choose initial data in the sector with
$f\Phi\Psi(3f+2\psi_\alpha\Phi)\neq0$, and solve near them the smooth
system
\[
\dot r=\Lambda_\alpha\Psi,\qquad
\dot\sigma=-f-\psi_\alpha\Phi,\qquad
\dot f=\frac{2\alpha\kappa f\Phi\Psi}{3f+2\psi_\alpha\Phi}.
\]
Its solution satisfies \eqref{eq:product-invariant-BC} and has
$\dot f\neq0$ at the initial point.

\emph{(ii) The case $\tau\neq0$, $\kappa+4\tau^2=0$.} Again the first
equation is trivially satisfied, and the identity
$2\tau^2r-\alpha\psi_\alpha=D_\alpha/r$, which is \eqref{eq:app-identities}
with $\kappa+4\tau^2=0$, reduces the second one to
\[
\dot f\Bigl(3f+\frac{2\Phi}{r}\Bigr)=0 .
\]
This holds if $f=-2\Phi/(3r)$, that is, if $(r,\sigma)$ solves
\[
\dot r=\Lambda_\alpha\Psi,\qquad
\dot\sigma=\Phi\Bigl(\frac{2}{3r}-\psi_\alpha\Bigr).
\]
Differentiating $f=-2\Phi/(3r)$ along such a solution gives
$\dot f=8\Phi\Psi/(9r^2)$, as in \eqref{eq:key-fprime-first}, which is
nonzero where $\Phi\Psi\neq0$.

For either system the remaining coordinate velocities are those of
$V$ in the chosen frame. Integrating them produces a local curve
transverse to the orbits. Its translates under the action give a
surface with tangent frame $(U,V)$ and the prescribed profile angle.
The shape and mean curvature formulas therefore apply to the
resulting surface, which is non-degenerate and biconservative.
\end{proof}

\section{Proper biharmonic Hopf tubes}\label{sec:biharmonic}

In this section we prove Theorem~\ref{thm:biharmonic-Hopf} and
Corollary~\ref{cor:biharmonic-invariant-radii}.

\subsection{Proof of Theorem~\ref{thm:biharmonic-Hopf}}

\begin{proof}
On a Hopf tube, $\nu=0$, $T=E_3$, and the horizontal lift computation
in Proposition~\ref{prop:CMC-Hopf} gives
$k_g=-\varepsilon\delta f$. Biharmonicity implies biconservativity,
so $f$ is constant by Theorem~\ref{thm:helix-equivalence}. Conversely,
a CMC Hopf tube satisfies the tangential equation since $\nu=0$.
For constant $f$, the normal component in \eqref{eq:bitension-general}
is
\[
\tau_2(\varphi)^\perp
=\varepsilon f\bigl(-\varepsilon\tr(A^2)+\varepsilon\Ric(\eta,\eta)\bigr)\eta
=f\bigl(\Ric(\eta,\eta)-\tr(A^2)\bigr)\eta.
\]
Indeed, since $\nablabar_X\eta=-AX$ is tangent,
\[
\bigl(\nablabar_{e_i}\nablabar_{e_i}\eta\bigr)^\perp
=\varepsilon\, g\bigl(\nablabar_{e_i}\nablabar_{e_i}\eta,\eta\bigr)\eta
=-\varepsilon\, g(Ae_i,Ae_i)\eta,
\]
so the pseudo-trace of the normal part of the second derivative of
$\eta$ is $-\varepsilon\tr(A^2)\eta$, while
$\nablabar_{\nabla_{e_i}e_i}\eta$ is tangent. The normal part of the
traced curvature term $\sum_i\epsilon_i\Rbar(e_i,\eta)e_i$ is
$-\varepsilon\Ric(\eta,\eta)\eta$.

Proposition~\ref{prop:helix-shape}, applied with $e_1=E_3$, gives
$Ae_1=\delta\tau e_2$ and $Ae_2=-\varepsilon\delta\tau e_1+fe_2$, so
that
\[
A^2e_1=\delta\tau Ae_2=-\varepsilon\tau^2e_1+\delta\tau f e_2,
\qquad
A^2e_2=-\varepsilon\delta\tau f e_1+(f^2-\varepsilon\tau^2)e_2,
\]
and hence $\tr(A^2)=f^2-2\varepsilon\tau^2$. Since $\eta$ is horizontal,
that is $\nu=0$, \eqref{eq:RicciOperator} gives
$\Ric(\eta,\eta)=g(Q\eta,\eta)=\varepsilon(\kappa+2\tau^2)$. Therefore
\[
\tau_2(\varphi)^\perp=f\bigl(\varepsilon(\kappa+4\tau^2)-f^2\bigr)\eta .
\]
Since $k_g^2=f^2$, for $f\neq0$ the normal component vanishes exactly
under \eqref{eq:biharmonic-Hopf}.
Finally, Theorem~\ref{thm:helix-equivalence} gives constant $f$ for
proper biharmonic constant-angle surfaces. If $\kappa+4\tau^2\neq0$,
Proposition~\ref{prop:CMC-Hopf} gives the local Hopf tube description
for every proper biharmonic CMC surface.
\end{proof}

\subsection{Proof of Corollary~\ref{cor:biharmonic-invariant-radii}}

\begin{proof}
For the rotational case put $\Lambda_+=\Lambda$ and $\psi_+=\psi$.
For the radial normal, the tubes in question have $f=-\psi_\pm(r_0)$,
so $k_g^2=\psi_\pm(r_0)^2$. Moreover,
\begin{equation}\label{eq:radii-identities}
\frac{\Lambda_\pm(r)}{r}+\psi_\pm(r)=\frac2r,
\qquad
\frac{\Lambda_\pm(r)}{r}-\psi_\pm(r)=\pm\frac{\kappa r}{2},
\qquad
\Bigl(\frac{\Lambda_\pm(r)}{r}\Bigr)^2=\psi_\pm(r)^2\pm\kappa.
\end{equation}

The circular cylinders and the tubes $\mathbf{x}_+$ are timelike. By
Theorem~\ref{thm:biharmonic-Hopf} their radii solve
$\psi_+(r_0)^2=\kappa+4\tau^2>0$. Since $\Lambda_+(r_0)>0$,
the last identity in \eqref{eq:radii-identities} gives
\[
\frac{\Lambda_+(r_0)}{r_0}=\sqrt{\psi_+(r_0)^2+\kappa}=\sqrt{2\kappa+4\tau^2},
\]
which requires $\kappa>-2\tau^2$, and then the first identity gives
\[
\frac2{r_0}=\frac{\Lambda_+(r_0)}{r_0}+\psi_+(r_0)
=\sqrt{2\kappa+4\tau^2}\pm\sqrt{\kappa+4\tau^2}.
\]
The value with the plus sign is always positive, and the one with the
minus sign is positive exactly when $\kappa>0$. Conversely, put
$a=\sqrt{2\kappa+4\tau^2}$, $b=\sqrt{\kappa+4\tau^2}$ and
$2/r_0=a\pm b>0$. Since $a^2-b^2=\kappa$,
\eqref{eq:radii-identities} gives
$\Lambda_+(r_0)/r_0-\psi_+(r_0)=\kappa/(a\pm b)=a\mp b$. Hence
$\Lambda_+(r_0)/r_0=a>0$ and $\psi_+(r_0)=\pm b$.

The tubes $\mathbf{x}_-$ are spacelike, so the condition is
$\psi_-(r_0)^2=-(\kappa+4\tau^2)>0$. Then
$\kappa<-4\tau^2\le0$, and \eqref{eq:radii-identities} gives
\[
\frac{\Lambda_-(r_0)}{r_0}=\sqrt{\psi_-(r_0)^2-\kappa}=\sqrt{-2\kappa-4\tau^2},
\qquad
\frac2{r_0}=\sqrt{-2\kappa-4\tau^2}\pm\sqrt{-\kappa-4\tau^2}.
\]
Both values are positive because $\kappa<0$. The converse follows as before, now
with $a=\sqrt{-2\kappa-4\tau^2}$, $b=\sqrt{-\kappa-4\tau^2}$ and
$a^2-b^2=-\kappa$.
\end{proof}

\appendix
\section{Sector data for the invariant computations}\label{app:sectors}

In this appendix we collect the quantities entering the computations of
Section~\ref{sec:invariant} and show how the two components of the
biconservative equation are obtained. The rotational and the boost
cases are treated simultaneously. In the rotational case we put
\[
\alpha=1,\qquad \Lambda_1=\Lambda,\qquad \psi_1=\psi,\qquad
D_1=\tau^2r^2-1=-\beta,
\]
while in the boost case $\Lambda_\alpha$, $\psi_\alpha$ and $D_\alpha$
are as in \eqref{eq:boost-lambda-psi} and \eqref{eq:boost-Dq}. In both
cases $q=\sqrt{|D_\alpha|}$, and we always assume $r>0$ and
$D_\alpha\neq0$. We shall repeatedly use the elementary identities
\begin{equation}\label{eq:app-identities}
\Lambda_\alpha+r\psi_\alpha=2,
\qquad
2\tau^2r-\alpha\psi_\alpha-\frac{(\kappa+4\tau^2)r}{4}=\frac{D_\alpha}{r},
\end{equation}
which follow at once from the definitions (for the second one note
that $\alpha\psi_\alpha=\alpha/r-\kappa r/4$).

\subsection{The eight sectors}\label{app:causal}
The following table collects, for each sector, the unit tangent field
$V$ orthogonal to the orbits, the unit normal $\eta$, the pair
$(\Phi,\Psi)$ and the causal data; as in Section~\ref{sec:invariant},
$c=\cos\sigma$, $s_0=\sin\sigma$, $C=\cosh\sigma$, $S=\sinh\sigma$.
\begin{center}
\small
\setlength{\tabcolsep}{4pt}
\renewcommand{\arraystretch}{1.25}
\begin{tabular}{l|c|c|c|c|c|c|c}
sector & $V$ & $\eta$ & $(\Phi,\Psi)$ & $\varepsilon$ & $g(U,U)$ & $g(V,V)$ & $q\,\nu$\\ \hline
rotational, $\beta<0$ & $cR+s_0W$ & $s_0R-cW$ & $(s_0,c)$ & $1$ & $-1$ & $1$ & $c$\\
rotational, $\beta>0$, timelike & $SR+CW$ & $CR+SW$ & $(C,S)$ & $1$ & $1$ & $-1$ & $-S$\\
rotational, $\beta>0$, spacelike & $CR+SW$ & $SR+CW$ & $(S,C)$ & $-1$ & $1$ & $1$ & $-C$\\ \hline
$\Omega_+$, $D_+<0$ & $cR+s_0W$ & $s_0R-cW$ & $(s_0,c)$ & $1$ & $-1$ & $1$ & $-c$\\
$\Omega_+$, $D_+>0$, timelike & $SR+CW$ & $CR+SW$ & $(C,S)$ & $1$ & $1$ & $-1$ & $S$\\
$\Omega_+$, $D_+>0$, spacelike & $CR+SW$ & $SR+CW$ & $(S,C)$ & $-1$ & $1$ & $1$ & $C$\\
$\Omega_-$, spacelike & $SR+CW$ & $CR+SW$ & $(C,S)$ & $-1$ & $1$ & $1$ & $S$\\
$\Omega_-$, timelike & $CR+SW$ & $SR+CW$ & $(S,C)$ & $1$ & $1$ & $-1$ & $C$
\end{tabular}
\end{center}
Moreover, by \eqref{eq:rot-UW} and \eqref{eq:boost-UW},
\begin{alignat*}{3}
g(E_3,U)&=\frac{\tau r}{q},&\qquad g(E_3,V)&=-\frac{\Phi}{q}
&\qquad&\text{(rotational case)},\\
g(E_3,U)&=-\frac{\alpha\tau r}{q},&\qquad g(E_3,V)&=\frac{\Phi}{q}
&\qquad&\text{(boost case)},
\end{alignat*}
and $g(T,X)=g(E_3,X)$ for every tangent vector $X$.

\subsection{Uniform formulas}\label{app:uniform}

\begin{lemma}\label{lem:app-uniform}
In each of the eight sectors,
\begin{align}
\frac{g(AV,V)}{g(V,V)}&=-\dot\sigma+\frac{\tau^2r\Lambda_\alpha\Phi}{D_\alpha},
\qquad
\frac{g(AU,U)}{g(U,U)}=-\frac{(2\tau^2r-\alpha\psi_\alpha)\Phi}{D_\alpha},
\label{eq:app-shape}\\
g(V,V)\,g(AV,U)&=-\frac{\alpha\tau(\kappa+4\tau^2)r^2}{4D_\alpha},
\label{eq:app-mixed}\\
\delta\nu\,g(E_3,U)&=-\frac{\alpha\tau r\Psi}{D_\alpha},
\qquad
\delta\nu\,g(E_3,V)=\frac{\Phi\Psi}{D_\alpha}.
\label{eq:app-E3}
\end{align}
\end{lemma}

\begin{proof}
The identities \eqref{eq:app-E3} follow directly from the last column of
the table and from the values of $g(E_3,U)$ and $g(E_3,V)$ given above,
recalling that $\delta=-1$ and $D_1=-\beta$ in the rotational case and
$\delta=1$ in the boost case. The identities \eqref{eq:app-shape} and
\eqref{eq:app-mixed} follow from
\eqref{eq:rot-connection1}--\eqref{eq:rot-connection3} and
\eqref{eq:boost-connection1}--\eqref{eq:boost-connection3}, using
$AX=-\nablabar_X\eta$, $U(r)=U(\sigma)=0$, $V(r)=\Lambda_\alpha\Psi$ and
$V(\sigma)=\dot\sigma$. The computation is carried out in detail for one
sector in Section~\ref{app:worked}; in the other sectors only the signs
of the frame vectors and of the connection coefficients change. We have
also checked \eqref{eq:app-shape}--\eqref{eq:app-E3} in all eight
sectors with a computer algebra system.
\end{proof}

Adding the two identities in \eqref{eq:app-shape} and using
$\Lambda_\alpha-2=-r\psi_\alpha$, we get
\[
f=-\dot\sigma+\frac{\Phi}{D_\alpha}\bigl(\tau^2r\Lambda_\alpha-2\tau^2r+\alpha\psi_\alpha\bigr)
=-\dot\sigma+\frac{\Phi}{D_\alpha}\bigl(-\tau^2r^2\psi_\alpha+\alpha\psi_\alpha\bigr)
=-\dot\sigma-\psi_\alpha\Phi,
\]
which is the mean curvature formula in \eqref{eq:rot-mean} and
\eqref{eq:boost-mean}. In the rotational case \eqref{eq:app-mixed} is
the second formula in \eqref{eq:rot-mean}, because $g(V,V)^2=1$ and
$D_1=-\beta$. In the boost case it is equivalent to
\eqref{eq:boost-mixed}, because $\varepsilon\,g(U,U)\,g(V,V)=-1$ and
$g(U,U)=\operatorname{sgn}D_\alpha$.

\subsection{The two components of the biconservative equation}\label{app:components}
Let $\Bcal$ be the left-hand side of \eqref{eq:LBCV-biconservative}.
Since $U(f)=0$, we have $\grad f=g(V,V)\dot f\,V$, and therefore
\begin{align*}
g(\Bcal,U)&=2g(V,V)\dot f\,g(AV,U)+2\delta(\kappa+4\tau^2)f\nu\,g(E_3,U),\\
g(\Bcal,V)&=2g(V,V)\dot f\,g(AV,V)+f\dot f+2\delta(\kappa+4\tau^2)f\nu\,g(E_3,V).
\end{align*}
By \eqref{eq:app-mixed} and \eqref{eq:app-E3}, the first component is
\begin{equation}\label{eq:app-BU}
g(\Bcal,U)=-\frac{\alpha\tau(\kappa+4\tau^2)r}{2D_\alpha}\bigl(r\dot f+4f\Psi\bigr),
\end{equation}
which is \eqref{eq:rot-component-U} in the rotational case and
\eqref{eq:boost-component-U} in the boost case. For the second
component, \eqref{eq:app-shape} and $\dot\sigma=-f-\psi_\alpha\Phi$ give
\[
g(V,V)\,g(AV,V)=f+\Phi\Bigl(\psi_\alpha+\frac{\tau^2r\Lambda_\alpha}{D_\alpha}\Bigr)
=f+\frac{(2\tau^2r-\alpha\psi_\alpha)\Phi}{D_\alpha},
\]
since
$\psi_\alpha D_\alpha+\tau^2r\Lambda_\alpha
=\tau^2r(r\psi_\alpha+\Lambda_\alpha)-\alpha\psi_\alpha
=2\tau^2r-\alpha\psi_\alpha$.
Together with \eqref{eq:app-E3} this yields
\begin{equation}\label{eq:app-BV}
g(\Bcal,V)=\dot f\Bigl(3f+\frac{2(2\tau^2r-\alpha\psi_\alpha)\Phi}{D_\alpha}\Bigr)
+\frac{2(\kappa+4\tau^2)f\Phi\Psi}{D_\alpha}.
\end{equation}
Finally, if $r\dot f+4f\Psi=0$, we substitute $\dot f=-4f\Psi/r$ in
\eqref{eq:app-BV} and use the second identity in
\eqref{eq:app-identities}:
\[
g(\Bcal,V)
=-\frac{4f\Psi}{r}\Bigl(3f+\frac{2\Phi}{D_\alpha}
\Bigl(2\tau^2r-\alpha\psi_\alpha-\frac{(\kappa+4\tau^2)r}{4}\Bigr)\Bigr)
=-\frac{4f\Psi}{r^2}\,(3rf+2\Phi).
\]
This is \eqref{eq:rot-component-V} and \eqref{eq:boost-component-V}.

\subsection{A worked sector}\label{app:worked}
We show in detail how the connection formulas produce
\eqref{eq:app-shape} and \eqref{eq:app-mixed} in the first boost
sector: $\alpha=1$, $\delta=1$, $D_+<0$, so that
$q^2=1-\tau^2r^2$, $\psi=\psi_+$, $\Lambda=\Lambda_+$,
\[
g(R,R)=g(W,W)=1,\quad g(\Theta,\Theta)=g(U,U)=-1,\quad
V=cR+s_0W,\quad \eta=s_0R-cW,
\]
and $(\Phi,\Psi)=(s_0,c)$, $\varepsilon=1$, $g(V,V)=1$.  We use
repeatedly $r\psi=1-\kappa r^2/4$, hence
\begin{equation}\label{eq:worked-identities}
\Lambda+r\psi=2,\qquad 1-r\psi+\tau^2r^2=\frac{(\kappa+4\tau^2)r^2}{4}.
\end{equation}

\smallskip\noindent\emph{Step 1: the mixed coefficient.}
Since $U=(\Theta-\tau rE_3)/q$ and $U(r)=0$,
\eqref{eq:boost-connection2}--\eqref{eq:boost-connection3} give
\[
\nablabar_UR=\frac{(\psi-\tau^2r)\Theta-\tau E_3}{q},\qquad
\nablabar_U\Theta=\frac{(\psi-\tau^2r)R}{q},\qquad
\nablabar_UE_3=\frac{\tau R}{q},
\]
and therefore, by \eqref{eq:worked-identities},
\[
\nablabar_UW=\frac{\nablabar_UE_3-\tau r\nablabar_U\Theta}{q}
=\frac{\tau(1-r\psi+\tau^2r^2)}{q^2}\,R
=\frac{\tau(\kappa+4\tau^2) r^2}{4q^2}\,R .
\]
This is where the factor $\kappa+4\tau^2$ enters.  Since
$U(\sigma)=0$, $\nablabar_U\eta=s_0\nablabar_UR-c\nablabar_UW$.  Using
$g(\Theta,W)=\tau r/q$ and $g(E_3,W)=1/q$ we get
$g(\nablabar_UR,W)=\tau(r\psi-\tau^2r^2-1)/q^2=-\tau(\kappa+4\tau^2) r^2/(4q^2)$,
so that
\[
g(AU,V)=-g(\nablabar_U\eta,cR+s_0W)
=\frac{\tau(\kappa+4\tau^2) r^2}{4q^2}\,(s_0^2+c^2)
=\frac{\tau(\kappa+4\tau^2) r^2}{4q^2},
\]
and $g(AV,U)=g(AU,V)$ by self-adjointness; this is
\eqref{eq:boost-mixed} with $\alpha=\varepsilon=1$, and
\eqref{eq:app-mixed}, since $g(V,V)=1$ and $D_+=-q^2$.

\smallskip\noindent\emph{Step 2: the mean curvature.}
Since $\nablabar_UW$ is a multiple of $R$, which is orthogonal to $U$,
\[
g(AU,U)=-s_0\,g(\nablabar_UR,U)
=-\frac{s_0}{q^2}\,g\bigl((\psi-\tau^2r)\Theta-\tau E_3,\Theta-\tau rE_3\bigr)
=-\frac{s_0(2\tau^2r-\psi)}{q^2}.
\]
For $g(AV,V)=g(\eta,\nablabar_VV)$ write
$\nablabar_VV=\dot\sigma(-s_0R+cW)+c\nablabar_VR+s_0\nablabar_VW$.
The first term contributes $-\dot\sigma$.  Since $R$ and $W$ have
constant length and are orthogonal, the remaining terms contribute
$-g(W,\nablabar_VR)$, and $\nablabar_VR=s_0\nablabar_WR$ with
\begin{align*}
\nablabar_WR&=\frac{\nablabar_{E_3}R-\tau r\nablabar_\Theta R}{q}
=\frac{\tau(1-r\psi)\Theta+\tau^2rE_3}{q},\\
g(W,\nablabar_WR)&=\frac{\tau^2r(2-r\psi)}{q^2}=\frac{\tau^2r\Lambda}{q^2}.
\end{align*}
Hence $g(AV,V)=-\dot\sigma-s_0\tau^2r\Lambda/q^2$ and, by
\eqref{eq:worked-identities},
\begin{align*}
f=g(AV,V)-g(AU,U)
&=-\dot\sigma+\frac{s_0\bigl(2\tau^2r-\tau^2r\Lambda-\psi\bigr)}{q^2}\\
&=-\dot\sigma+\frac{s_0\psi(\tau^2r^2-1)}{q^2}
=-\dot\sigma-\psi s_0,
\end{align*}
which is \eqref{eq:boost-mean}.
Since $g(V,V)=1$, $g(U,U)=-1$ and $D_+=-q^2$, the expressions of
$g(AV,V)$ and $g(AU,U)$ found above are \eqref{eq:app-shape} in this
sector.

In this sector $\nu=-c/q$, $g(E_3,U)=-\tau r/q$ and
$g(E_3,V)=s_0/q$, in accordance with \eqref{eq:app-E3}. Inserting these
values in Section~\ref{app:components}, the $U$-component of
\eqref{eq:LBCV-biconservative} is
$\tau(\kappa+4\tau^2)r(r\dot f+4fc)/(2q^2)$ and, when $r\dot f+4fc=0$,
its $V$-component is $-4fc(3rf+2s_0)/r^2$.\\

\noindent {\em Use of AI}.\quad {During the preparation of this work the author used Claude (Anthropic), through the Claude Code environment, to check some computations, to verify bibliographic references, and to revise parts of the text. After using this tool, the author reviewed and edited the content as needed and take full responsibility for the content of the article.}

\end{document}